\documentclass[11pt]{amsart}
\usepackage{amsmath,amssymb}
\usepackage[letterpaper,hmargin=1.15in,vmargin=0.94in]{geometry}
\usepackage{needspace}
\usepackage{caption}
\usepackage{tikz}
\usetikzlibrary{positioning,fit,arrows.meta,backgrounds,calc}
\usepackage[colorlinks=true,citecolor=blue,linkcolor=black,urlcolor=black]{hyperref}
\hypersetup{pdftitle={Powers of edge ideals of gap-free graphs have linear quotients eventually}}
\definecolor{matchingblue}{RGB}{31,81,129}
\definecolor{matchingred}{RGB}{158,48,46}
\definecolor{matchinggreen}{RGB}{23,106,83}
\tikzset{vertex/.style={circle,draw,inner sep=1pt,minimum size=6.5mm},
         aedge/.style={matchingred,dashed,very thick},
         bedge/.style={matchingblue,very thick},
         joinedge/.style={matchinggreen,densely dotted,ultra thick},
         nonedge/.style={gray,dotted,thick},
         gedge/.style={thick},
         aonly/.style={vertex,fill=matchingred!18},
         bonly/.style={vertex,fill=matchingblue!18},
         box/.style={draw,rounded corners,align=center,font=\small,inner sep=4pt}}

\newtheorem{theorem}{Theorem}[section]
\newtheorem{lemma}[theorem]{Lemma}
\newtheorem{corollary}[theorem]{Corollary}

\theoremstyle{definition}
\newtheorem{definition}[theorem]{Definition}
\newtheorem{example}[theorem]{Example}
\newtheorem{question}[theorem]{Question}
\newtheorem{setting}[theorem]{Setting}
\theoremstyle{remark}
\newtheorem{remark}[theorem]{Remark}
\DeclareMathOperator{\lcm}{lcm}
\DeclareMathOperator{\supp}{supp}
\newenvironment{figurehere}{\par\medskip\noindent\begin{minipage}{\linewidth}\centering}{\end{minipage}\par\medskip}
\newcommand{\G}{\mathcal G}
\newcommand{\Gd}{\widehat G}
\newcommand{\MA}{M_A}
\newcommand{\MB}{M_B}

\title{Powers of edge ideals of gap-free graphs have linear quotients eventually}
\author[Chau]{Trung Chau}
\address{Department of Mathematics, University of Manitoba, 420 Machray Hall, 186 Dysart
Road, Winnipeg, MB R3T 2N2 Canada}
\email{chauchitrung1996@gmail.com}


\begin{document}
\begin{abstract}
    Let $I(G)$ denote the edge ideal of a graph $G$. We define an invariant $q_0$ dependent only on $G$ and prove that $G$ is gap-free if and only if $I(G)^q$ has linear quotients for every $q\geq q_0$. The Nevo--Peeva conjecture on gap-free graphs, recently independently proved by Dupont García and Hà, follows as a corollary. Our proof is constructive and based on an analysis of generators of $I(G)^q$ via matching theory.
\end{abstract}
\maketitle

\section{Introduction}

Let $G$ be a finite simple graph. The
\emph{edge ideal} of $G$ is
\[
I(G)=(uv:\{u,v\}\in E(G))\subseteq \Bbbk[V(G)],
\]
where $\Bbbk$ is a field and $\Bbbk[V(G)]$ is the polynomial ring whose variables are the vertices of $G$. Edge ideals were introduced by Villarreal \cite{Villarreal} and subsequently developed as a theory  by
Simis, Vasconcelos, and Villarreal \cite{SVV}. Edge ideals have inspired many researchers and become the foundation of what we now know as combinatorial commutative algebra. For a survey of their
algebraic and combinatorial properties, see 
\cite{MoreyVillarreal}.

Let $I$ be a monomial ideal and let $\G(I)$ denote its unique minimal monomial generating set. We say that $I$ has \emph{linear quotients} if elements of $\G(I)$
admit an order $B_1,\dots,B_t$ such that $(B_1,\dots,B_{i-1})\colon B_i$
is generated by variables for each $i=2,\dots,t$. 
Such an order is called a \emph{linear-quotient order}. We adopt the convention that the zero ideal also has linear quotients. For general properties of
linear-quotient orders, see  \cite{JZ}. An ideal generated in degree $d$ has a \emph{linear resolution} if, for every $i$, the $i$th module in its minimal free resolution is generated in degree $d+i$. For an ideal generated in a single degree, linear quotients imply a linear resolution \cite{HT}, so having a linear resolution is a weaker property. It is a fundamental property in commutative algebra, but is technically harder to show. There has been much work that shows a monomial ideal has a linear resolution by proving that it has linear quotients (some are mentioned below).

Fröberg \cite{Froberg} proved arguably the most inspirational result in combinatorial commutative algebra, that an edge ideal has a linear resolution if and only if the complement of the corresponding graph is chordal, i.e., it has no induced cycle of length at least four. Later on, Herzog, Hibi, and Zheng \cite{HHZ} showed that
if $I(G)$ has a linear resolution, then so does $I(G)^q$ for any $q\geq 1$. These raise a natural question: which graphs $G$ satisfy the algebraic property that $I(G)^q$ has a linear resolution for $q\gg 0$? Nevo and Peeva \cite[Open Problem~1.11(1)]{NP} conjectured that the answer is gap-free graphs. We say that two disjoint edges of a graph form a \emph{gap} if no edge of the graph joins an endpoint of one to an endpoint of the other, and a graph is \emph{gap-free} if no two of its edges form a gap. Equivalently, a graph is gap-free if and only if its complement does not have an induced 4-cycle; see Figure~\ref{fig:gap}. 
Many partial answers  (not using linear quotients) to the Nevo--Peeva conjecture have been obtained \cite{Banerjee,Erey,Erey2,MV,Nevo}. In November 2026, two proofs of the Nevo--Peeva conjecture were obtained independently by Dupont García \cite{DG} and Hà \cite{Ha}, and both use algebraic methods to obtain the linear resolution property.

\begin{figurehere}
\begin{tikzpicture}[x=1.25cm,y=1.05cm]
\begin{scope}
\node[vertex] (w) at (0,0) {$w$};
\node[vertex] (x) at (1,0) {$x$};
\node[vertex] (y) at (0,-1) {$y$};
\node[vertex] (z) at (1,-1) {$z$};
\draw[gedge] (w)--(x) (y)--(z);
\node[font=\small] at (0.5,-1.75) {a gap};
\end{scope}
\begin{scope}[xshift=3.2cm]
\node[vertex] (w) at (0,0) {$w$};
\node[vertex] (x) at (1,0) {$x$};
\node[vertex] (y) at (0,-1) {$y$};
\node[vertex] (z) at (1,-1) {$z$};
\draw[gedge] (w)--(x)--(z)--(y);
\node[font=\small] at (0.5,-1.75) {no gap};
\end{scope}
\begin{scope}[xshift=6.6cm,yshift=-0.45cm]
\foreach \ang/\t in {90/1,162/2,234/3,306/4,18/5}
  \node[vertex] (y\t) at (\ang:0.72cm) {\scriptsize$\t$};
\draw[gedge] (y1)--(y2)--(y3)--(y4)--(y5)--(y1);
\node[font=\small] at (0,-1.3) {$C_5$ is gap-free};
\end{scope}
\end{tikzpicture}

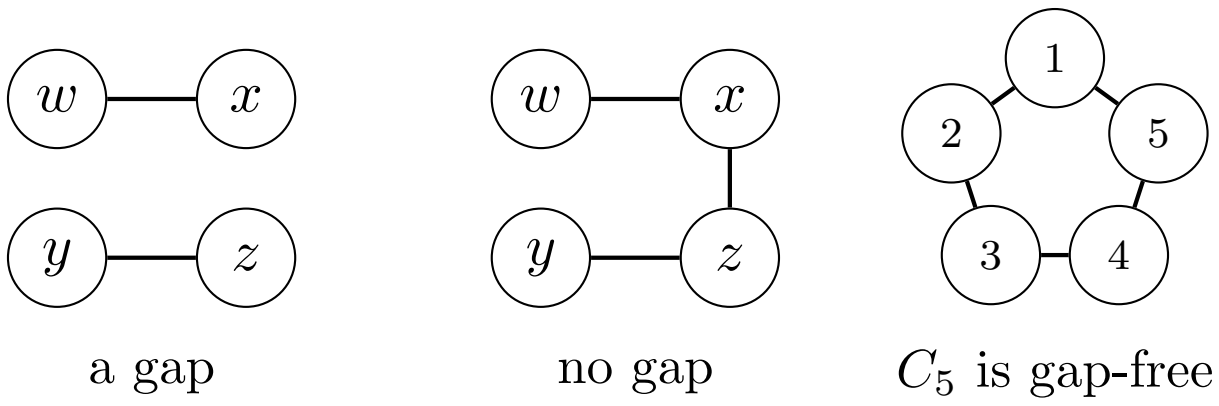
\captionof{figure}{Left: the edges $wx$ and $yz$ form a gap. Middle: the edges $wx$ and $yz$ do not form a gap since the edge $xz$ joins them. Right:
any two disjoint edges of the five-cycle are joined by an edge.}
\label{fig:gap}
\end{figurehere}

Historically, the Nevo--Peeva conjecture has also been attacked with
linear quotients:
\begin{itemize}
\item Herzog and Hibi \cite{HHdepth} showed that if the complement of $G$
is chordal, then every power of $I(G)$ has linear quotients; see also
\cite{DAli,HH}.
\item Hoefel and Whieldon \cite{HW} gave explicit linear-quotient orders
for all powers of the edge ideal of the complement of a path, a co-chordal
graph, and, beyond the co-chordal case, for the square of the edge ideal of
the complement of a cycle (excluding the 4-cycle).
\item Ferrò, Murgia, and Olteanu \cite{FMO} extended the result of Hoefel
and Whieldon on all powers from complements of paths to anti-$d$-paths.
\item Basser, Diethorn, Miranda, and Stinson-Maas \cite{BDMS} extended the
result of Hoefel and Whieldon on complements of cycles from the square to
all powers from the second onward; see also \cite{Landsittel}.
\item Erey, Faridi, Hà, Hibi, Kara, and Morey \cite{EFHHKM} studied how
linear quotients behave under graph operations such as vertex duplication
and expansion, and constructed gap-free graphs containing a cricket, a
diamond, a 4-cycle, and a 5-cycle whose powers from the second onward have
linear quotients.
\item Erey, Hà, Hibi, Kara, and Morey \cite{EHHKM} proved linear quotients
for every power from the second onward when the matching number is three.
\end{itemize}
Building on this story, we shall show that large enough powers of edge ideals of gap-free graphs have linear quotients, and along the way obtain a third proof of  the Nevo--Peeva conjecture.

\subsection{Statement of the results}
Fix a graph $G$. The \emph{neighborhood} $N_G(v)$ of a vertex $v$ consists of the vertices adjacent to $v$.
For a set $W$ of vertices, the induced graph $G[W]$ has vertex set $W$
and all edges of $G$ with both endpoints in $W$. An \emph{independent set} of $G$
contains no adjacent pair of vertices, and the \emph{independence number} $\alpha(G)$
is its largest possible size. A \emph{matching} of $G$ is a set of edges no two
of which share an endpoint, and the largest possible size of a matching
is the \emph{matching number} $\nu(G)$.

\begin{definition}\label{def:threshold}
Let $G$ be a graph with no isolated vertices.
\begin{enumerate}
\item For each vertex $v$, the \emph{threshold} of $v$ is
$a_v^G=\alpha(G[N_G(v)])$. We shall drop the superscript $G$ when it is clear from context. Since $v$ is not isolated, $a_v\ge1$.
\item The \emph{bounding monomial} is $M_0(G)=\prod_v v^{a_v-1}$. We shall drop $G$ when it is clear from context. A generator
of $I(G)^q$ divides $M_0$ exactly when its exponent at every vertex $v$
is below the threshold $a_v$. We call such generators \emph{bounded}.
\item Define a graph $G^\circ$ that has  $a_v-1$ vertices for each vertex $v$ of $G$,
called the copies of $v$ (none if $a_v=1$, in particular). Two copies are adjacent in $G^\circ$ exactly
when the vertices they copy are adjacent in $G$. In the terminology of
Section~\ref{sec:matchings}, $G^\circ$ is the parallelization of $G$ by
the vector $(a_v-1)_v$.
\end{enumerate}
\end{definition}

The first result reduces linear quotients to the bounded generators.

\Needspace{6\baselineskip}
\begin{theorem}[Reduction to bounded generators, Theorem~\ref{thm:reduction-main}]\label{thm:reduction}
Let $G$ be a gap-free graph with no isolated vertices, and let $q\ge1$. Then
$I(G)^q$ has linear quotients if and only if the ideal generated by the
bounded generators of $I(G)^q$ has linear quotients. 
\end{theorem}

The second result gives an explicit bound on $q$ for when $I(G)^q$ has linear quotients.

\Needspace{6\baselineskip}
\begin{theorem}[An explicit bound, Theorem~\ref{thm:bound-main}]\label{thm:bound}
Let $G$ be a gap-free graph with no isolated vertices. Then $I(G)^q$ has linear
quotients for every
\[
q\ge q_0:=\max\{1,\nu(G^\circ)\}.
\]
\end{theorem}

If $G'$ is the graph $G$ without its isolated vertices, then $I(G)^q$ has linear quotients if and only if so does $I(G')^q$; this follows directly from definitions. For this reason, with some technical modifications, Theorems~\ref{thm:reduction} and \ref{thm:bound} can be stated for graphs with isolated vertices. To avoid more notation, we shall stick with our hypothesis. The Nevo--Peeva conjecture now follows immediately.

\begin{corollary}
Let $G$ be a gap-free graph. Then $I(G)^q$ has a linear
resolution for any $q\gg 0$. 
\end{corollary}

Conversely, if some power of $I(G)$ has a linear resolution, then $G$ is
gap-free, by a result of Francisco, Hà, and Van Tuyl
\cite[Proposition~1.8]{NP}; see also Corollary~\ref{cor:gapfree}.

Erey, Faridi, Hà, Hibi, Kara, and Morey also asked whether it is true that if $I(G)^q$ has linear quotients, then so do all higher powers of $I(G)$ \cite[Conjecture~1.2]{EFHHKM}. Our results mean that  only the positive powers below
$\nu(G^\circ)$ need to be checked for this conjecture, and by Theorem~\ref{thm:reduction}, for
each of these powers it suffices to order the bounded generators.

\subsection{Ideas of the proof}
Let $v_1,\dots,v_n$ be the vertices of $G$. The linear-quotient order on
$\G(I(G)^q)$ is built in many steps. The bounded generators are first (with no particular order on them for now). Next
look at the generators whose exponent at $v_n$ is at least $a_{v_n}$ and whose
exponent at each of $v_1,\dots,v_{n-1}$ is below the corresponding threshold. These are
then sorted by a tuple attached to $v_n$ (equation~\eqref{eq:vertex-order}).
We then proceed similarly with $v_{n-1},v_{n-2},\dots, v_1$ and obtain our order of $\G(I(G)^q)$. At each step,  appending generators never destroys linear quotients
(Lemma~\ref{lem:append}), so this order is a linear-quotient order of $I(G)^q$ if and only if the restriction of this order on
the bounded generators is a linear-quotient order; this is Theorem~\ref{thm:reduction}. 

To check linear quotients we use a standard reformulation
(Lemmas~\ref{lem:witness} and~\ref{lem:exchange-witness}). For two
generators $A,B$ where $A$ is before $B$, it suffices to find a generator
$C=Bx/y$ before $B$ with $\deg_x(A)>\deg_x(B)$. The main step (Lemma~\ref{lem:layer}) produces such a $C$ when $B$ is not bounded, that is, when $\deg_v(B)\ge a_v$ for some vertex $v$. The method is via representing $A$ and $B$ with matchings of a parallelization
of $G$. The symmetric difference of the two matchings is the disjoint union of alternating paths and
cycles. The monomial $C$ comes from an analysis of this graph. 

\subsection{Outline}
Section~\ref{sec:prelim} recalls the colon ideal formula for monomial ideals, and Section~\ref{sec:matchings} recalls the parallelization of a graph and how matchings of the parallelization can be used to represent generators of powers of edge ideals. Section~\ref{sec:one-vertex} contains the key step,
Lemma~\ref{lem:layer}, and is dedicated to proving it only.
Section~\ref{sec:global} applies this lemma successively at each vertex
and proves the main theorems. Section~\ref{sec:examples} provides examples and discusses the size of our bound.\\

\noindent\textbf{Acknowledgment.} Chau gratefully acknowledges that this research was supported in part by the Pacific Institute for the Mathematical Sciences and a grant from the Simons Foundation International [SFI-MPS-T-Institutes-00020822, OY]. We thank Arvind Kumar, A. V. Jayanthan, and Aniketh Sivakumar and various helpful discussion. We also thank Huy T\`ai H\`a and Thiago Holleben for the constant encouragement and advices regarding the preparation of this work.

\noindent\textbf{AI Disclosure.} ChatGPT-6.2 Sol was used in this project. At first the target was the Nevo-Peeva conjecture. We saw a path to linear quotients via its strategy, and after pushing it, a proof of linear quotients comes out. The mathematical arguments and proofs presented here were subsequently  written
and independently verified by the author. This article also incorporates many suggestions from Claude Opus 5.5. The authors take full responsibility for the correctness
of all results and arguments in the paper.

\section{Monomial colons and exchanges}\label{sec:prelim}

\subsection*{Conventions}
Throughout, $G$ is a graph with no isolated vertices and $q\ge1$.
We write $uv$ both for the edge $\{u,v\}$ and for the corresponding
monomial. A \emph{generator} is an element
of $\G(I(G)^q)$. When we refer to a pair $(A,B)$ of generators, $A$ is the
earlier one in the order under consideration and $B$ the later one. As a
rule, the upper-case letters $A,B,C$ denote generators, lower-case letters
such as $u,v,w,x,y,z$ denote vertices of $G$, and $p,p',p''$,
$p_0,p_1,\dots$ denote copies (vertices of the parallelization of
Section~\ref{sec:matchings}).

\subsection{The colon formula}
If $J=(A_1,\dots,A_t)$ is a monomial ideal and $B$ is a monomial,
then it is standard (see \cite[Proposition 1.2.2]{HH}) that 
\begin{equation}\label{eq:colon}
 (A_1,\dots,A_t)\colon B=
 \left(\frac{A_1}{\gcd(A_1,B)},\dots,\frac{A_t}{\gcd(A_t,B)}\right).
\end{equation}

A linear-quotient order can thus be characterized as follows.

\begin{lemma}[{\cite[Lemma~2.1]{EFHHKM}}]\label{lem:witness}
Let $B_1,\dots,B_t$ be distinct monomials of the same degree. The order
$B_1,\dots,B_t$ is a linear-quotient order if and only if for all $i<j$ there is $l<j$ such
that $B_l/\gcd(B_l,B_j)$ is a single variable dividing
$B_i/\gcd(B_i,B_j)$. Such a $B_l$ is called a \emph{witness} for the
pair $(B_i,B_j)$.
\end{lemma}

\subsection{Surplus vertices and exchanges}

For a monomial $B$ and a variable $u$, we write $\deg_u(B)$ for the
exponent of $u$ in $B$.

\begin{definition}\label{def:exchange}
Let $A,B$ be generators of $I(G)^q$.
\begin{enumerate}
\item A vertex $x$ is a \emph{surplus vertex} of the pair $(A,B)$ if
$\deg_x(A)>\deg_x(B)$, and a \emph{deficit vertex} if
$\deg_x(A)<\deg_x(B)$.
\item An \emph{exchange} of $B$ is a generator of the form
$C=Bx/y$, where $y\neq x$ are vertices and $y$ divides $B$. We say that
$C$ \emph{gains} $x$ and \emph{loses} $y$.
\end{enumerate}
\end{definition}

\begin{lemma}[Witnesses are exchanges]\label{lem:exchange-witness}
Let $A,B,C$ be generators of $I(G)^q$ with $A\ne B$. Then $C/\gcd(C,B)$ is a
variable dividing $A/\gcd(A,B)$ if and only if $C$ is an exchange of $B$ that
gains a surplus vertex of $(A,B)$. In that case
\begin{equation}\label{eq:lcm}
C\mid\lcm(A,B).
\end{equation}
\end{lemma}

\begin{proof}
If $C/\gcd(C,B)=x$, then $B/\gcd(C,B)$ also has degree one, say
$B/\gcd(C,B)=y$, so $C=Bx/y$ with $x\ne y$. The variable $x$ divides
$A/\gcd(A,B)$ exactly when $\deg_x(A)>\deg_x(B)$. The converse is
direct. Finally $\deg_x(C)=\deg_x(B)+1\le\deg_x(A)$, and every other
exponent of $C$ is at most the corresponding exponent of $B$.
\end{proof}

Thus a witness for $(A,B)$ in the sense of Lemma~\ref{lem:witness} is the
same as an exchange of $B$ that precedes $B$ and gains a surplus vertex of $(A,B)$.

\begin{lemma}[{\cite[Proposition~2.6]{HMRZ}, \cite[Proposition~3.1]{HSF}}]\label{lem:restrict}
Let $I$ be a monomial ideal generated in a single degree, and suppose an
order of $\G(I)$ is a linear-quotient order. Then the subsequence of
generators dividing a fixed monomial $M$ is a linear-quotient order of the
ideal it generates.
\end{lemma}

\subsection{Examples}

\Needspace{6\baselineskip}
\begin{example}[The four-vertex path]
\label{ex:p4}
Let $G$ be the path $w-x-y-z$ (Figure~\ref{fig:p4}). For the order
$xy,\ yz,\ wx$, we have
\[
(xy)\colon yz=(x),\qquad (xy,yz)\colon wx=(y,yz)=(y),
\]
so it is a linear-quotient order, with witness $xy=wx\cdot y/w$ for the
pair $(yz,wx)$. 

\begin{figurehere}
\begin{tikzpicture}[x=1.4cm]
\foreach \i/\t in {0/w,1/x,2/y,3/z}
  \node[vertex] (\t) at (\i,0) {$\t$};
\draw[thick] (w)--(x) (y)--(z);
\draw[bedge] (x)--(y);
\end{tikzpicture}

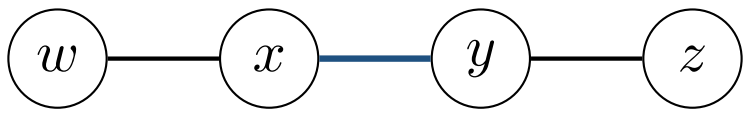
\captionof{figure}{The path of Example~\ref{ex:p4}. The edge $xy$ is
the witness for the pair $(yz,wx)$.}
\label{fig:p4}
\end{figurehere}
\end{example}

\begin{example}[Two disjoint edges]
\label{ex:gap}
Suppose $G$ consists of the two edges $wx$ and $yz$. The products in
power $q$ are $(wx)^i(yz)^{q-i}$ for $0\le i\le q$. For two distinct
products, the quotient of one by their gcd is a positive power of $wx$
or $yz$. The colon at the second generator in any order is
therefore principal, generated in degree at least two.
\end{example}

\Needspace{6\baselineskip}
\begin{example}[The bound for the four-vertex path]\label{ex:p4bound}
On the path from Example~\ref{ex:p4}, the thresholds are $(1,2,2,1)$
in path order. Each end has one neighbor, while at each inner vertex the
two neighbors are independent. Thus $M_0=xy$, and $G^\circ$ consists of
one edge between the copies of $x$ and $y$. Theorem~\ref{thm:bound}
gives linear quotients for every $q\ge1$. 
\end{example}

\section{Products of edges as matchings}\label{sec:matchings}

\subsection{Parallelization}

\begin{definition}\label{def:duplicated}
For a vector $\mathbf m=(m_u)_{u\in V(G)}$ of nonnegative integers, the
\emph{parallelization} $G^{\mathbf m}$ of $G$ has vertex set
$\{(u,i):u\in V(G),\ 1\le i\le m_u\}$. The vertex $(u,i)$ is the
\emph{$i$th copy of $u$}, and we write $\pi(u,i)=u$. Two copies $(u,i)$
and $(w,j)$ are adjacent exactly when $uw\in E(G)$. In particular, copies
of the same vertex are never adjacent.

Fix an integer $N$ with $N\ge 2q$ and $N\ge a_u$ for every vertex $u$, and
let $\Gd=G^{(N,\dots,N)}$ be the parallelization with $N$ copies of every
vertex. It has vertex
set $\{(u,i):u\in V(G),\ 1\le i\le N\}$.
\end{definition}

To keep vertices of $G$ and vertices of $\Gd$ apart, we call the
latter \emph{copies} and use letters $p,p_0,p_1,\dots$ for them. The
graph $G^\circ$ of Definition~\ref{def:threshold} is the parallelization
$G^{(a_u-1)_u}$, which is the subgraph of $\Gd$ induced on the copies
$(u,i)$ with $i\le a_u-1$.

The parallelization is standard in the study of edge ideals; see
Martínez-Bernal, Morey, and Villarreal \cite[Section~2]{MMV} and Lam and
Trung \cite[Definition~1.3]{LT}. It is obtained by repeated vertex
duplication in the sense of \cite[Definition~3.1]{EFHHKM}, and in graph
theory it is called a blow-up. Copies of the same vertex are not adjacent.
This differs from the operation called parallelization (or expansion) in
\cite[Section~1]{EHHKM}, where the two copies are joined by an edge.

A \emph{factorization} of a generator $B\in\G(I(G)^q)$ is a multiset of
$q$ edges of $G$ whose monomials multiply to $B$. A generator usually
has several factorizations.

\begin{definition}\label{def:represent}
A matching $M$ of $\Gd$ \emph{represents} the monomial
$\pi(M)=\prod_{pp'\in M}\pi(p)\pi(p')$. The multiset of edges
$\{\pi(p)\pi(p'):pp'\in M\}$ is the factorization of $\pi(M)$ induced
by $M$. A matching representing $B$ is \emph{standard} if, for every
vertex $u$, the copies of $u$ it covers are exactly
$(u,1),\dots,(u,\deg_u(B))$.
\end{definition}

\begin{lemma}[Products as matchings]\label{lem:represent}
A monomial of degree $2q$ is a generator of $I(G)^q$ if and only if it is
represented by a matching of size $q$ in $\Gd$. Every factorization of a
generator $B$ is induced by some standard matching representing $B$.
\end{lemma}

\begin{proof}
Given a factorization of $B$, list its $\deg_u(B)$ occurrences of each
vertex $u$, assign them the copies $(u,1),\dots,(u,\deg_u(B))$ in any
order, and replace each factor by the edge between the copies assigned
to its two endpoints. These edges are disjoint, so they form a standard
matching inducing the factorization. Conversely, each edge of a matching
of size $q$ projects to an edge of $G$, so $\pi(M)$ is a product of $q$
edges.
\end{proof}

Lam and Trung \cite[Lemmas~1.2 and~1.5 and Definition~1.3]{LT} use this
construction to test monomial membership in an ordinary power, via a
weighted matching and its realization as a matching in a
parallelization.
Lemma~\ref{lem:represent} is a rephrasing of these results of Lam and Trung.

\begin{example}\label{ex:repeated}
The product $(wx)(xy)=wx^2y$ is represented by the standard matching
\[
\{(w,1)(x,1),\,(x,2)(y,1)\},
\]
and $(wx)^2=w^2x^2$ by $\{(w,1)(x,1),\,(w,2)(x,2)\}$. The two matchings share the edge
$(w,1)(x,1)$, and their other edges form a path through
$(w,2)$, $(x,2)$ and $(y,1)$ (Figure~\ref{fig:repeated}).
\begin{figurehere}
\begin{tikzpicture}[x=2.1cm]
\foreach \i/\t/\lab in {0/p1/{(w,1)},1/p2/{(x,1)},2.4/w/{(w,2)},3.4/x/{(x,2)},4.4/y/{(y,1)}}
  \node[vertex,font=\scriptsize,minimum size=9mm] (\t) at (\i,0) {$\lab$};
\draw[gedge] (p1)--node[below=2pt,font=\scriptsize] {common} (p2);
\draw[aedge] (w)--node[below=2pt,text=black,font=\scriptsize,align=center] {only in\\ $w^2x^2$} (x);
\draw[bedge] (x)--node[below=2pt,text=black,font=\scriptsize,align=center] {only in\\ $wx^2y$} (y);
\end{tikzpicture}

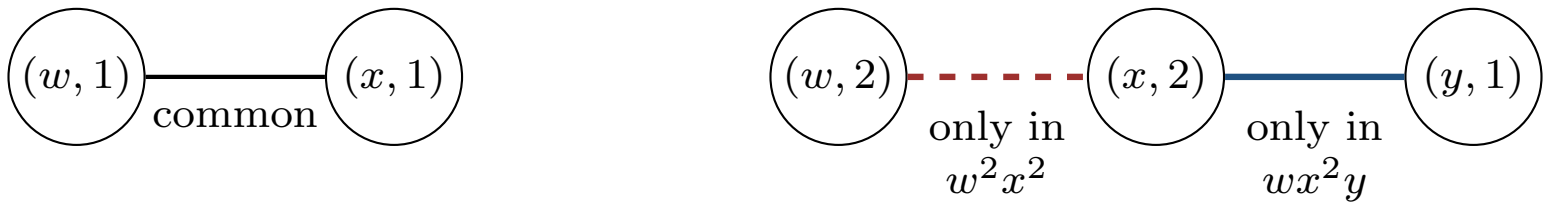
\captionof{figure}{The two matchings of Example~\ref{ex:repeated}. With
$A=w^2x^2$ and $B=wx^2y$, the dashed edge is an $A$-edge and the solid
blue edge a $B$-edge; $(w,2)$ is $A$-only and $(y,1)$ is $B$-only.}
\label{fig:repeated}
\end{figurehere}
Replacing the edge $(x,2)(y,1)$ by $(w,2)(x,2)$ turns the first matching
into the second, that is, it performs the exchange
$wx^2y\mapsto wx^2y\cdot w/y=w^2x^2$.
\end{example}

\subsection{Comparing two matchings}\label{subsec:two-matchings}

Throughout this subsection, $A$ and $B$ are distinct generators of $I(G)^q$
and $\MA,\MB$ are standard matchings of $\Gd$ representing them.

\begin{definition}\label{def:symdiff}
An edge lying in both $\MA$ and $\MB$ is \emph{common}. A noncommon edge
of $\MA$ is an \emph{$A$-edge}, and a noncommon edge of $\MB$ is a
\emph{$B$-edge}. The \emph{difference graph} $\Delta$ is the subgraph of
$\Gd$ formed by all $A$-edges and $B$-edges. A copy covered by $\MA$ but
not by $\MB$ is \emph{$A$-only}; a copy covered by $\MB$ but not by $\MA$
is \emph{$B$-only}.
\end{definition}

In the figures, $A$-edges are dashed (red) and $B$-edges are solid
(blue).

\begin{lemma}[Structure of the difference graph]\label{lem:components}
\begin{enumerate}
\item Each component of $\Delta$ with at least one edge is a path or an
even cycle whose edges alternate between $A$-edges and $B$-edges.
\item The endpoints of the paths are exactly the $A$-only and the
$B$-only copies.
\item Every $A$-only copy is a copy of a surplus vertex of $(A,B)$, and
every $B$-only copy is a copy of a deficit vertex. Every surplus vertex
has an $A$-only copy, and every deficit vertex has a $B$-only copy.
\end{enumerate}
\end{lemma}

\begin{proof}
A copy lies on at most one edge of each matching, so every copy has
degree at most two in $\Delta$, with at most one $A$-edge and at most one
$B$-edge. Statement (1) then follows. A copy covered by both matchings either lies on
a common edge, and then on no edge of $\Delta$, or lies on one $A$-edge
and one $B$-edge. A copy covered by exactly one matching has degree one
in $\Delta$. Statement (2) then follows. Since both matchings are standard, the copy
$(u,i)$ is $A$-only exactly when $\deg_u(B)<i\le\deg_u(A)$, and $B$-only
exactly when $\deg_u(A)<i\le\deg_u(B)$. Statement (3) then follows.
\end{proof}

In particular, no vertex has both an $A$-only and a $B$-only copy.
A path is an \emph{$AB$-path} if one endpoint is $A$-only and the other
$B$-only, an \emph{$AA$-path} if both endpoints are $A$-only, and a
\emph{$BB$-path} if both endpoints are $B$-only.

\begin{definition}\label{def:switch}
For a set $K$ of edges of $\Delta$ (a component or part of one),
\emph{switching $\MB$ along $K$} means replacing $\MB$ by the symmetric
difference $\MB\triangle K$: the $B$-edges of $K$ are removed and its
$A$-edges are inserted.
\end{definition}

Switching along a whole component always gives a matching. The four kinds
of components are drawn in Figure~\ref{fig:components}, and the effect of
switching along each is as follows.
\begin{center}
\begin{tabular}{ll}
\textbf{Component} & \textbf{Effect of switching $\MB$ along it}\\
\hline
Cycle & the same copies are covered; the monomial is still $B$\\
$AB$-path & the $A$-only end is gained and the $B$-only end is lost\\
$AA$-path & both ends are gained and one edge is added\\
$BB$-path & both ends are lost and one edge is removed
\end{tabular}
\end{center}
Switching along all components turns $\MB$ into $\MA$. Since
$|\MA|=|\MB|=q$, the number of $AA$-paths equals the number of
$BB$-paths. Switching along an $AB$-path from an $A$-only copy of $x$ to
a $B$-only copy of $y$ produces a matching representing the exchange
$Bx/y$.

\begin{figurehere}
\begin{tikzpicture}[x=0.95cm,y=0.95cm]
\begin{scope}
\node[vertex,minimum size=4.5mm] (c1) at (0,0) {};
\node[vertex,minimum size=4.5mm] (c2) at (1,0) {};
\node[vertex,minimum size=4.5mm] (c3) at (1,-1) {};
\node[vertex,minimum size=4.5mm] (c4) at (0,-1) {};
\draw[aedge] (c1)--(c2) (c3)--(c4);
\draw[bedge] (c2)--(c3) (c4)--(c1);
\node[font=\small] at (0.5,-1.7) {cycle};
\end{scope}
\begin{scope}[xshift=2.4cm,yshift=-0.5cm]
\node[aonly,minimum size=4.5mm] (p0) at (0,0) {};
\node[vertex,minimum size=4.5mm] (p1) at (1,0) {};
\node[bonly,minimum size=4.5mm] (p2) at (2,0) {};
\draw[aedge] (p0)--(p1); \draw[bedge] (p1)--(p2);
\node[font=\small] at (1,-1.2) {$AB$-path};
\end{scope}
\begin{scope}[xshift=5.9cm,yshift=-0.5cm]
\node[aonly,minimum size=4.5mm] (p0) at (0,0) {};
\node[vertex,minimum size=4.5mm] (p1) at (1,0) {};
\node[vertex,minimum size=4.5mm] (p2) at (2,0) {};
\node[aonly,minimum size=4.5mm] (p3) at (3,0) {};
\draw[aedge] (p0)--(p1) (p2)--(p3); \draw[bedge] (p1)--(p2);
\node[font=\small] at (1.5,-1.2) {$AA$-path};
\end{scope}
\begin{scope}[xshift=10.3cm,yshift=-0.5cm]
\node[bonly,minimum size=4.5mm] (p0) at (0,0) {};
\node[vertex,minimum size=4.5mm] (p1) at (1,0) {};
\node[vertex,minimum size=4.5mm] (p2) at (2,0) {};
\node[bonly,minimum size=4.5mm] (p3) at (3,0) {};
\draw[bedge] (p0)--(p1) (p2)--(p3); \draw[aedge] (p1)--(p2);
\node[font=\small] at (1.5,-1.2) {$BB$-path};
\end{scope}
\end{tikzpicture}
\captionof{figure}{The four kinds of components of the difference graph
$\Delta$. Dashed (red) edges are $A$-edges and solid (blue) edges are
$B$-edges. Red-shaded copies are $A$-only and blue-shaded copies are
$B$-only; the unshaded copies are covered by both matchings.}
\label{fig:components}
\end{figurehere}

\subsection{Prefixes and detours}\label{subsec:prefix}

Let $P$ be a path component of $\Delta$ with at least one $A$-only
endpoint. We \emph{orient} $P$ from an $A$-only endpoint and write its
copies as $p_0,p_1,\dots,p_\ell$, with $p_0$ $A$-only. The index $i$ is the
\emph{position} of $p_i$. Since $p_0$ is not covered by $\MB$, the edge
$p_0p_1$ is an $A$-edge, and in general
\[
p_ip_{i+1}\ \text{is an $A$-edge if $i$ is even, and a $B$-edge if $i$ is odd.}
\]
For $1\le r$ with $2r\le\ell$, the \emph{even prefix} $P_{2r}$ is the
subpath $p_0,\dots,p_{2r}$. Its last edge $p_{2r-1}p_{2r}$ is a $B$-edge
(Figure~\ref{fig:prefix}).

\begin{figurehere}
\begin{tikzpicture}[x=1.3cm]
\foreach \i in {0,...,6}
  \node[vertex] (p\i) at (\i,0) {$p_\i$};
\node[aonly] at (0,0) {$p_0$};
\node[bonly] at (6,0) {$p_6$};
\begin{scope}[on background layer]
\node[fill=matchinggreen!12,rounded corners,fit=(p0)(p4),inner sep=4pt] {};
\end{scope}
\foreach \i/\j in {0/1,2/3,4/5} \draw[aedge] (p\i)--(p\j);
\foreach \i/\j in {1/2,3/4,5/6} \draw[bedge] (p\i)--(p\j);
\foreach \i in {0,...,6} \node[font=\scriptsize,below=6pt] at (p\i) {\i};
\node[font=\scriptsize,matchinggreen,above=7pt] at (2,0) {even prefix $P_4$};
\end{tikzpicture}
\captionof{figure}{An $AB$-path oriented from its $A$-only end $p_0$, with
positions written below. Edges starting at an even position are $A$-edges.
The shaded part is the even prefix $P_4$; switching along it gains
$\pi(p_0)$ and loses $\pi(p_4)$ (Lemma~\ref{lem:prefix}).}
\label{fig:prefix}
\end{figurehere}

\begin{lemma}[Prefix switch]\label{lem:prefix}
Switching $\MB$ along the edges of an even prefix $P_{2r}$ gives a matching
that covers $p_0$, leaves $p_{2r}$ uncovered, and agrees with $\MB$ on all
other copies. It represents $Bx/z$, where $x=\pi(p_0)$ and
$z=\pi(p_{2r})$. Moreover, every edge of $\MB$ not on $P_{2r}$ is disjoint
from $P_{2r}$.
\end{lemma}

\begin{proof}
The prefix has $r$ $A$-edges and $r$ $B$-edges. Every copy
$p_1,\dots,p_{2r-1}$ lies on one $A$-edge and one $B$-edge of the prefix,
so it stays covered. The copy $p_0$ gains the edge $p_0p_1$, and
$p_{2r}$ loses the edge $p_{2r-1}p_{2r}$. Each of $p_1,\dots,p_{2r}$ is
covered by a $B$-edge of the prefix and $p_0$ is not covered by $\MB$, so
no other edge of $\MB$ meets the prefix.
\end{proof}

\begin{lemma}[Detour]\label{lem:detour}
In the situation of Lemma~\ref{lem:prefix}, let $p'p''$ be an edge of $\MB$
not on $P_{2r}$, and suppose $p_{2r}$ is adjacent to $p'$ in $\Gd$. Remove
the $B$-edges of $P_{2r}$ and the edge $p'p''$, and insert the $A$-edges of
$P_{2r}$ and the edge $p_{2r}p'$. The result is a matching representing
$Bx/\pi(p'')$, where $x=\pi(p_0)$. See Figure~\ref{fig:detour}.
\end{lemma}

\begin{proof}
By Lemma~\ref{lem:prefix}, switching along the prefix leaves $p_{2r}$
uncovered and does not touch $p'p''$. Replacing $p'p''$ by $p_{2r}p'$
covers $p_{2r}$ again and uncovers $p''$. In total $p_0$ is gained and
$p''$ is lost.
\end{proof}

\begin{figurehere}
\begin{tikzpicture}[x=1.45cm,y=1cm]
\begin{scope}
\node[font=\small,anchor=east] at (-0.4,0) {before:};
\node[vertex] (p0) at (0,0) {$p_0$};
\node[vertex] (p1) at (1,0) {$p_1$};
\node[vertex] (p2) at (2,0) {$p_2$};
\node[vertex,draw=gray] (p3) at (3,0) {\color{gray}$p_3$};
\node[gray] (pd) at (3.8,0) {$\cdots$};
\node[vertex] (c) at (2.6,-1.35) {$p'$};
\node[vertex] (d) at (3.8,-1.35) {$p''$};
\draw[aedge] (p0)--(p1);
\draw[bedge] (p1)--(p2);
\draw[aedge,draw=matchingred!40] (p2)--(p3);
\draw[bedge,draw=matchingblue!40] (p3)--(pd);
\draw[nonedge] (p2)--node[left=1pt,text=black,font=\scriptsize] {adjacent in $\Gd$} (c);
\draw[bedge] (c)--node[below=5pt,text=black,font=\scriptsize] {edge of $\MB$} (d);
\node[font=\scriptsize,gray,anchor=west] at (4.05,0) {rest of $P$};
\end{scope}
\begin{scope}[yshift=-3.3cm]
\node[font=\small,anchor=east] at (-0.4,0) {after:};
\node[vertex] (q0) at (0,0) {$p_0$};
\node[vertex] (q1) at (1,0) {$p_1$};
\node[vertex] (q2) at (2,0) {$p_2$};
\node[vertex] (qc) at (2.6,-1.35) {$p'$};
\node[vertex,fill=gray!15] (qd) at (3.8,-1.35) {$p''$};
\draw[bedge] (q0)--(q1);
\draw[bedge] (q2)--(qc);
\node[below=5pt,font=\scriptsize] at (q0) {gained};
\node[below=5pt,font=\scriptsize] at (qd) {lost};
\end{scope}
\end{tikzpicture}

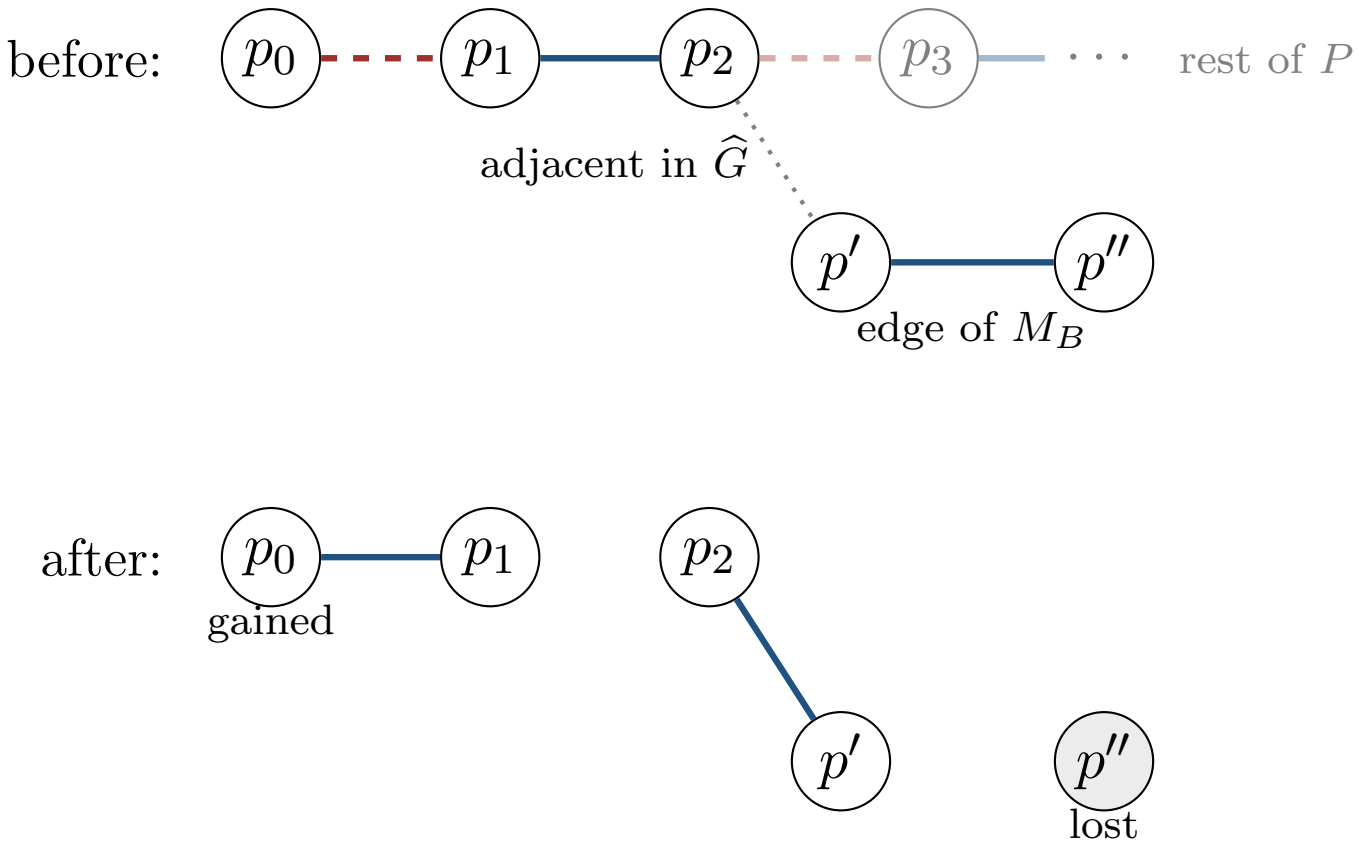
\captionof{figure}{A detour after the even prefix $p_0,p_1,p_2$ of a path
$P$. Top: the prefix (dashed $A$-edge, solid $B$-edge), the rest of $P$
(faded), and an edge $p'p''$ of $\MB$ off the prefix, typically not on
$P$ at all. Bottom: the new matching. The edges $p_1p_2$ and $p'p''$ have
been replaced by $p_0p_1$ and $p_2p'$, so $\pi(p_0)$ is gained and
$\pi(p'')$ is lost.}
\label{fig:detour}
\end{figurehere}

The edge $p'p''$ need not lie on $P$. If $P$ continues past $p_{2r}$, the
choice $p'=p_{2r+1}$, $p''=p_{2r+2}$ is allowed, but then the detour is
just the prefix switch along $P_{2r+2}$. In all applications in
Section~\ref{sec:one-vertex}, $p''$ is a copy of the vertex $v$ fixed
there, the edge $p'p''$ does not lie on $P$, and the point of the detour is
that the lost vertex $\pi(p'')$ is $v$.

\section{The order at one vertex}\label{sec:one-vertex}

\subsection{Partners and conflicts}
Fix a vertex $v$, and let $N_G[v]=N_G(v)\cup\{v\}$ be its
closed neighborhood. Thus $V(G)\setminus N_G[v]$ is the set of vertices
other than $v$ that are not adjacent to $v$, and $a_v=\alpha(G[N_G(v)])$.
Every edge at $v$ has the form $vd$ with $d\in N_G(v)$, and $a_v\ge1$.
Figure~\ref{fig:local} illustrates the definitions below.

\begin{figurehere}
\begin{tikzpicture}[x=1.15cm,y=0.9cm]
\node[vertex] (v) at (0,0) {$v$};
\foreach \i/\y in {1/1.5,2/0.5,3/-0.5,4/-1.5}
  \node[vertex] (d\i) at (2.4,\y) {$d_\i$};
\foreach \i/\y in {1/0.8,2/-0.8}
  \node[vertex] (r\i) at (5,\y) {$r_\i$};
\begin{scope}[on background layer]
\node[draw=gray,dashed,rounded corners=12pt,fit=(d1)(d4),inner sep=6pt,
      label=above:{$N_G(v)$}] {};
\node[draw=gray,dashed,rounded corners=12pt,fit=(r1)(r2),inner sep=6pt,
      label=above:{$V(G)\setminus N_G[v]$}] {};
\end{scope}
\draw[gray!55] (v)--(d2) (v)--(d4);
\draw[bedge] (v) to[bend left=12] (d1);
\draw[bedge] (v) to[bend right=12] (d1);
\draw[bedge] (v)--(d3);
\draw[gedge] (d1)--(d2) (d2)--(d3) (d3)--(d4);
\draw[gedge] (d1)--(r1) (d3)--(r1) (d4)--(r2) (r1)--(r2);
\node[font=\scriptsize,align=center] at (0,-1.5) {no edges from $v$\\ to $V(G)\setminus N_G[v]$};
\end{tikzpicture}

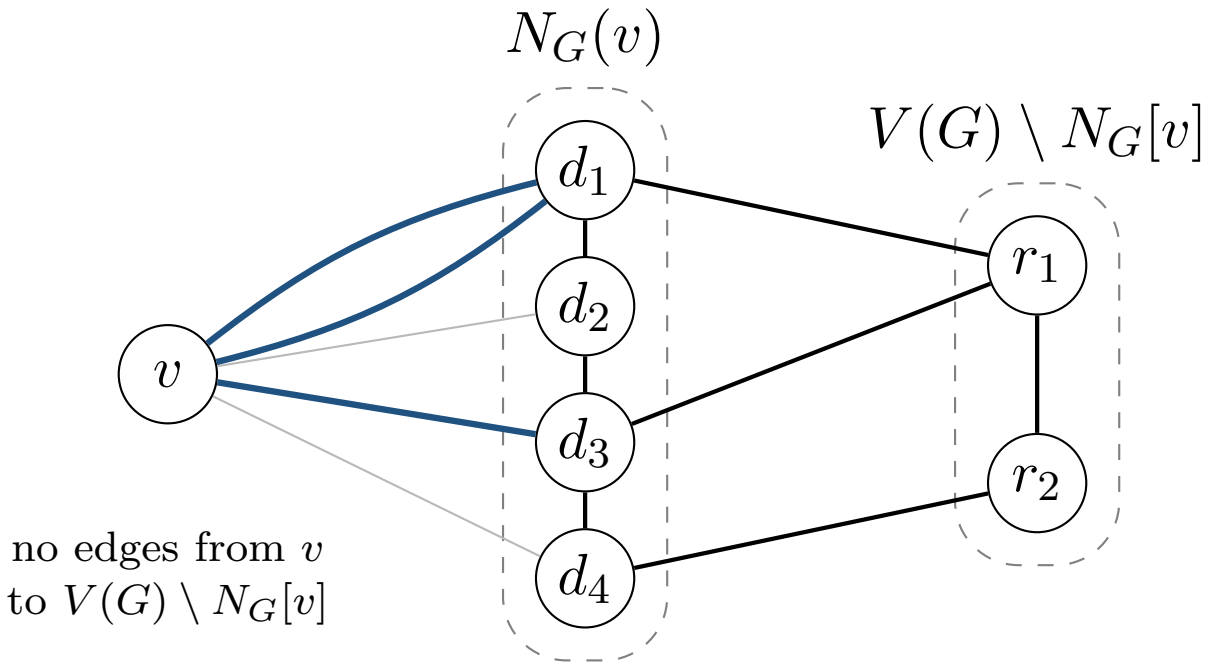
\captionof{figure}{The vertex $v$, its neighborhood $N_G(v)$ and the remaining
vertices $V(G)\setminus N_G[v]$. Here $\alpha(G[N_G(v)])=2$, so $a_v=2$. The thick edges are the
$v$-factors of a factorization $F$ (Definition~\ref{def:partners}):
$vd_1$ twice and $vd_3$ once, so $m_{v,d_1}(F)=2$, $m_{v,d_3}(F)=1$ and
$\supp_v(F)=\{d_1,d_3\}$. This partner set is independent, so $\kappa_v(F)=0$.
Replacing $vd_3$ by $vd_2$ would make $d_1,d_2$ partners in conflict, with
conflict number $3$.}
\label{fig:local}
\end{figurehere}

All quantities defined below depend on the fixed vertex $v$, which we
record as a subscript.

\begin{definition}\label{def:partners}
Let $F$ be a factorization of a generator $B$.
\begin{enumerate}
\item The factors of $F$ of the form $vd$ are the \emph{$v$-factors}.
For $d\in N_G(v)$, let $m_{v,d}(F)$ be the number of $v$-factors equal to $vd$.
The vertices $d$ with $m_{v,d}(F)>0$ are the \emph{partners} of $v$ in $F$,
and they form the \emph{partner set}
\[
\supp_v(F)=\{d\in N_G(v): m_{v,d}(F)>0\},
\]
the support of the function $d\mapsto m_{v,d}(F)$. Note that
$\sum_{d}m_{v,d}(F)=\deg_v(B)$.
\item A partner $d$ is \emph{in conflict} if it is adjacent to another
partner. The \emph{conflict number} of $F$ at $v$ is
\[
\kappa_v(F)=\sum_{d\in \supp_v(F)\text{ in conflict}} m_{v,d}(F).
\]
\item Define $c_v(B)=\min_F\kappa_v(F)$, the minimum over all
factorizations of $B$, and let $s_v(B)$ be the largest size $|\supp_v(F)|$
among the factorizations with $\kappa_v(F)=c_v(B)$. A factorization $F$ is
\emph{optimal} if $\kappa_v(F)=c_v(B)$ and $|\supp_v(F)|=s_v(B)$.
\end{enumerate}
\end{definition}

For a matching $M$ of $\Gd$, the partners, partner set and conflict
number of $M$ are those of the factorization induced by $M$. Thus the
partners of $M$ are the vertices $\pi(p')$ over the edges $p'p''\in M$
with $p''$ a copy of $v$.

Clearly $\kappa_v(F)=0$ if and only if $\supp_v(F)$ is independent. For example,
the $v$-factors $vw,vw,vx$ give $\supp_v(F)=\{w,x\}$; their contribution to
$\kappa_v(F)$ is $3$ if $wx$ is an edge and $0$ otherwise. Erey, Hà, Hibi,
Kara, and Morey \cite[Ordering~1.5]{EHHKM} also minimize over
factorizations when ordering the generators after an edge addition.

\begin{example}[The conflict number depends on the factorization]
Take the complete graph on $v,w,x,y$ and let $B=v^2w^2xy$.
In $(vw)^2(xy)$, the partner set is $\{w\}$ and the conflict number is
zero. In $(vw)(vx)(wy)$, the partners $w,x$ are adjacent and the conflict
number is two. Thus $c_v(B)=0$. An independent set in a complete graph
has at most one vertex, so $s_v(B)=1$.
\end{example}

\begin{lemma}[Comparison with one factorization]\label{lem:factorization-bound}
If $C$ has a factorization $F$, then
\[
(c_v(C),-s_v(C))\le_{\mathrm{lex}}(\kappa_v(F),-|\supp_v(F)|).
\]
\end{lemma}

\begin{proof}
By definition $c_v(C)\le\kappa_v(F)$. If equality holds, then $F$ is one of
the factorizations over which $s_v(C)$ is maximized, so
$s_v(C)\ge|\supp_v(F)|$.
\end{proof}

\begin{lemma}[A repeated partner]\label{lem:repeat}
Let $F$ be a factorization of $B$ with $\deg_v(B)\ge a_v$. If $\supp_v(F)\cup\{z\}$
is independent for some $z\in N_G(v)\setminus \supp_v(F)$, then $m_{v,d}(F)\ge2$ for some
partner $d$, and replacing one factor $vd$ by $vz$ gives a factorization of
$Bz/d$ whose partner set $\supp_v(F)\cup\{z\}$ is independent and strictly
larger.
\end{lemma}

\begin{proof}
The set $\supp_v(F)\cup\{z\}$ is independent in $G[N_G(v)]$, so $|\supp_v(F)|+1\le a_v\le
\deg_v(B)=\sum_dm_{v,d}(F)$. Hence the $\deg_v(B)$ $v$-factors involve at most
$\deg_v(B)-1$ distinct partners, and some partner repeats. After the
replacement $d$ is still a partner.
\end{proof}

\subsection{The order}
Order the variables of $V(G)\setminus N_G[v]$ first and then those of $N_G(v)$, each group in a
fixed order chosen once and for all, and let $\mathbf e(B)$ be the vector
of exponents of $B$ at the vertices of $V(G)\setminus\{v\}$ in this order. Write
$\deg_{V(G)\setminus N_G[v]}(B)=\sum_{u\in V(G)\setminus N_G[v]}\deg_u(B)$. Define $A\prec_v B$ if the tuple
\begin{equation}\label{eq:vertex-order}
\tau_v(A)=\bigl(\deg_v(A),\ c_v(A),\ -s_v(A),\ -\deg_{V(G)\setminus N_G[v]}(A),\ -\mathbf e(A)\bigr)
\end{equation}
is lexicographically smaller than $\tau_v(B)$. In words, generators are
compared first by increasing exponent of $v$, then by increasing conflict
number, then by decreasing number of partners, then by decreasing
exponent sum over $V(G)\setminus N_G[v]$, and finally by decreasing exponent vector.
The first and last entries record all exponents, so $\tau_v(A)=\tau_v(B)$
forces $A=B$. Thus $\prec_v$ is a strict total order on $\G(I(G)^q)$.

\Needspace{8\baselineskip}
\begin{example}[An exchange with fixed exponent of $v$]
\label{ex:relabel}
For the path $w-v-x-r$, we have $N_G(v)=\{w,x\}$, $V(G)\setminus N_G[v]=\{r\}$, and
$\alpha(G[N_G(v)])=2$. In the third power take
\[
A=(xr)^3,\qquad B=(vw)^2(xr),\qquad C=(vw)(vx)(xr).
\]
Here $\deg_v(A)=0$ and $\deg_v(B)=\deg_v(C)=2$. Since $r$ is a
leaf with neighbor $x$, every factorization of $B$ contains $xr$.
The two remaining factors are $vw$, so $c_v(B)=0$ and $s_v(B)=1$.
The displayed factorization of $C$ has the independent partner set
$\{w,x\}$, giving $c_v(C)=0$ and $s_v(C)=2$. Hence $C\prec_v B$.
Also $C=Bx/w$ is an exchange gaining $x$, which is a surplus vertex of
$(A,B)$ (Figure~\ref{fig:relabel}). So $C$ is a witness for $(A,B)$ in
any order that respects $\prec_v$.
\begin{figurehere}
\begin{tikzpicture}[x=2.9cm]
\foreach \i/\t in {0/w,1/v,2/x,3/r}
  \node[vertex] (\t) at (\i,0) {$\t$};
\draw[bedge] (w)--node[above,text=black,font=\scriptsize] {remove one $vw$} (v);
\draw[joinedge] (v)--node[above,text=black,font=\scriptsize] {insert $vx$} (x);
\draw[gedge] (x)--node[above,font=\scriptsize] {keep $xr$} (r);
\end{tikzpicture}

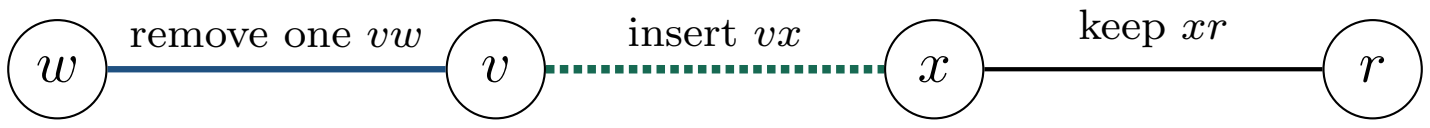
\captionof{figure}{The exchange $C=Bx/w$ of Example~\ref{ex:relabel}: one
factor $vw$ of $B$ is replaced by $vx$.}
\label{fig:relabel}
\end{figurehere}
\end{example}

\subsection{The exchange lemma}
The rest of this section proves the following statement.

\begin{lemma}[Exchange at a vertex]\label{lem:layer}
Let $G$ be gap-free, let $v$ be a vertex, and let $A,B\in\G(I(G)^q)$ with
$A\prec_v B$ and $\deg_v(B)\ge a_v$. Then there is an exchange $C=Bx/y$
of $B$ such that $x$ is a surplus vertex of $(A,B)$ and $C\prec_v B$.
\end{lemma}

By Lemma~\ref{lem:exchange-witness}, such a $C$ is a witness for $(A,B)$
whenever it precedes $B$. We call an exchange as in the conclusion an
\emph{earlier exchange} for $(A,B)$.

Figure~\ref{fig:roadmap} shows how the lemmas of this section combine.

\begin{figurehere}
\begin{tikzpicture}[node distance=7mm and 6mm,>={Stealth[length=2mm]}]
\node[box] (al) {Lemma~\ref{lem:align}\\ aligning $v$-factors};
\node[box,right=of al] (dr) {Lemma~\ref{lem:direct-replace}\\ direct replacements};
\node[box,right=of dr] (pr) {Lemma~\ref{lem:prefix-replace}\\ prefixes ending in $N_G(v)$};
\node[box,below=of dr,fill=matchinggreen!10] (pb) {Lemma~\ref{lem:path-balance}\\ balance and parity\\ \scriptsize(uses gap-free)};
\node[box,below=of pb] (sr) {Lemma~\ref{lem:surplus-r}\\ a surplus vertex in $N_G(v)$};
\node[box,left=of sr] (sc) {Lemma~\ref{lem:support-count}\\ counting partners};
\node[box,right=of sr] (if) {Lemma~\ref{lem:independent-flips}\\ independence};
\node[box,below=of sr,very thick] (ex) {Lemma~\ref{lem:layer}: exchange at a vertex};
\draw[->] (dr)--(pr); \draw[->] (dr)--(pb); \draw[->] (pr)--(pb);
\draw[->] (pb)--(sr); \draw[->] (pr.south) to[bend left=25] (sr.north east);
\draw[->] (pb)--(if); \draw[->] (dr.south east) -- ([xshift=4mm]if.north);
\draw[->] (sr)--(if); \draw[->] (al)--(sc);
\draw[->,rounded corners] (al.west) -| ([xshift=-5mm]sc.west) |- (ex.west);
\draw[->] (sc)--(ex); \draw[->] (if)--(ex); \draw[->] (sr)--(ex);
\end{tikzpicture}
\captionof{figure}{Structure of the proof of Lemma~\ref{lem:layer}. An
arrow from one lemma to another means that the second proof uses the first.
Each lemma assumes that there is no earlier exchange and derives a
restriction on $A$ and $B$; the last step shows that these restrictions are
incompatible. Lemmas~\ref{lem:factorization-bound}, \ref{lem:repeat},
\ref{lem:prefix} and~\ref{lem:detour}, used throughout, are omitted.}
\label{fig:roadmap}
\end{figurehere}

\begin{setting}\label{not:standing}
Until the end of this section we fix $v$, $A$ and $B$ as in
Lemma~\ref{lem:layer}, write $k=\deg_v(B)\ge a_v$, and argue by
contradiction:
\begin{center}
\emph{we assume that there is no earlier exchange for $(A,B)$.}
\end{center}
We also fix the following data.
\begin{enumerate}
\item An optimal factorization $F_B$ of $B$, with partner set $S=\supp_v(F_B)$.
\item A factorization $F_A$ of $A$, with partner set $T=\supp_v(F_A)$, chosen
optimal when $\deg_v(A)=k$ and arbitrary otherwise.
\item Standard matchings $\MA$ and $\MB$ inducing $F_A$ and $F_B$, chosen
as in Lemma~\ref{lem:align} below.
\end{enumerate}
Neither the factorizations nor the standard matchings are unique; we fix
one choice satisfying Lemma~\ref{lem:align}. All statements below refer to
this choice, and the contradiction we reach concerns only $A$ and $B$.
A \emph{$v$-edge} is an edge of $\Gd$ with one end a copy of $v$; its other
end is a copy of a vertex of $N_G(v)$, and that vertex is the \emph{partner}
of the $v$-edge. We
always write a $v$-edge as $p'p''$, with $p'$ the copy of the partner and
$p''$ the copy of $v$.
\end{setting}

Since $A\prec_v B$, we have $\deg_v(A)\le k$, so $v$ is never a surplus
vertex.

\begin{lemma}[Aligning the $v$-factors]\label{lem:align}
The standard matchings in Setting~\ref{not:standing} can be chosen so
that, for every $d\in N_G(v)$, exactly $\min\{m_{v,d}(F_A),m_{v,d}(F_B)\}$ of the edges
between copies of $v$ and copies of $d$ are common. With this choice:
\begin{enumerate}
\item every vertex of $S\cap T$ is the partner of a common $v$-edge;
\item if $\deg_v(A)=k$, every copy of $v$ is covered by both matchings,
so no copy of $v$ is an endpoint of a path of $\Delta$. Consequently,
switching $\MB$ along a whole $AB$-path or a cycle does not change the
exponent of $v$.
\end{enumerate}
\end{lemma}

\begin{proof}
Let $r_d=\min\{m_{v,d}(F_A),m_{v,d}(F_B)\}$. Both standard matchings cover the
first $\deg_v(A)$ copies of $v$, and both cover the copies
$(d,i)$ with $i\le\min\{\deg_d(A),\deg_d(B)\}$, a range of size at least
$r_d$. Since $\sum_dr_d\le\deg_v(A)$, we may assign to the $r_d$ shared
factors $vd$ the same pairs of copies in both matchings, using distinct
copies of $v$ for distinct pairs. The remaining occurrences of each vertex
are assigned to its remaining copies, as in the proof of
Lemma~\ref{lem:represent}. For each $d$, the remaining factors $vd$ occur
in only one of $F_A$ and $F_B$, so no further common edge between copies of
$v$ and copies of $d$ arises. Statement (1) then follows. A copy covered by both matchings is not an
endpoint by Lemma~\ref{lem:components}, and the endpoints of an
$AB$-path have the vertices that are gained and lost. Statement (2) then
follows.
\end{proof}

\subsection{Direct replacements}

\begin{lemma}[Direct replacements]\label{lem:direct-replace}
In Setting~\ref{not:standing}:
\begin{enumerate}
\item no surplus vertex is adjacent to a vertex of $S$;
\item if some surplus vertex lies in $N_G(v)$, then $c_v(B)=0$ and every
surplus vertex in $N_G(v)$ belongs to $S$.
\end{enumerate}
\end{lemma}

\begin{proof}
(1) If a surplus vertex $x$ is adjacent to $d\in S$, replace one factor
$vd$ of $F_B$ by $dx$. This gives the exchange $C=Bx/v$ with
$\deg_v(C)<\deg_v(B)$, so $C\prec_v B$, an earlier exchange.

(2) Let $x\in N_G(v)$ be a surplus vertex. By (1), $x$ has no neighbor in $S$.

If $c_v(B)>0$, choose a partner $d$ in conflict; then $d\ne x$ because
$d$ has a neighbor in $S$. Replace one factor $vd$ by $vx$. The resulting
factorization of $C=Bx/d$ has partner set contained in $S\cup\{x\}$. The
vertex $x$ is not in conflict, and no retained partner acquires a new
neighbor among the partners. The removed factor counted one toward
$\kappa_v(F_B)$. Hence the new conflict number is at most $c_v(B)-1$, and
by Lemma~\ref{lem:factorization-bound}, $C\prec_v B$.

If $c_v(B)=0$ and $x\notin S$, then $S\cup\{x\}$ is independent, and
Lemma~\ref{lem:repeat} gives an exchange $C=Bx/d$ with conflict number
zero and $s_v(C)\ge|S|+1$, so again $C\prec_v B$.
\end{proof}

\subsection{\texorpdfstring{Prefixes that reach $N_G(v)$}{Prefixes that reach the neighborhood}}

\begin{lemma}[Prefixes ending in $N_G(v)$]\label{lem:prefix-replace}
In Setting~\ref{not:standing}, let $P_{2r}=p_0,\dots,p_{2r}$ be an even
prefix of a path of $\Delta$ such that $\pi(p_0)\in V(G)\setminus N_G[v]$ and no $p_i$ is a
copy of $v$. Then $\pi(p_{2r})\notin N_G(v)$.
\end{lemma}

\begin{proof}
Suppose $z=\pi(p_{2r})\in N_G(v)$, and let $x=\pi(p_0)$, a surplus vertex in
$V(G)\setminus N_G[v]$. No edge of $P_{2r}$ is a $v$-edge, so by Lemma~\ref{lem:prefix}
every $v$-edge of $\MB$ is disjoint from the prefix.

\emph{Case 1: $z$ has a neighbor $d\in S$.} Let $p'p''$ be a $v$-edge of
$\MB$ with $\pi(p')=d$ and $p''$ a copy of $v$. Since $zd\in E(G)$, the
copies $p_{2r}$ and $p'$ are adjacent, and Lemma~\ref{lem:detour} gives
the exchange $C=Bx/v$, an earlier exchange.

\emph{Case 2: $z$ has no neighbor in $S$.} Switch $\MB$ along the prefix;
by Lemma~\ref{lem:prefix} this represents $Bx/z$ and leaves $p_{2r}$
uncovered, while all $v$-edges of $\MB$ remain. Now choose a $v$-edge
$p'p''$ with $\pi(p')=d\in S$ and replace it by $p_{2r}p''$, which is an
edge of $\Gd$ because $z\in N_G(v)$ (Figure~\ref{fig:case2}). The result
represents
\[
C=\frac{Bx}{z}\cdot\frac{vz}{vd}=\frac{Bx}{d},
\]
\begin{figurehere}
\begin{tikzpicture}[x=1.35cm,y=1.1cm]
\node[aonly] (p0) at (0,0) {$p_0$};
\node[vertex] (p1) at (1,0) {$p_1$};
\node (dots) at (2,0) {$\cdots$};
\node[vertex,font=\scriptsize] (pm) at (3,0) {$p_{2r-1}$};
\node[vertex,font=\scriptsize] (pe) at (4,0) {$p_{2r}$};
\node[vertex] (pv) at (4,-1.3) {$p''$};
\node[vertex] (pd) at (2.6,-1.3) {$p'$};
\draw[aedge] (p0)--(p1);
\draw[bedge] (p1)--(dots) (pm)--(pe);
\draw[aedge] (dots)--(pm);
\draw[bedge] (pd)--node[below,text=black,font=\scriptsize] {removed} (pv);
\draw[joinedge] (pe)--node[right,text=black,font=\scriptsize] {inserted} (pv);
\node[font=\scriptsize,above=4pt] at (pe.north) {copy of $z\in N_G(v)$};
\node[font=\scriptsize,below=4pt] at (pv.south) {copy of $v$};
\node[font=\scriptsize,below=4pt] at (pd.south) {copy of $d\in S$};
\node[font=\scriptsize,above=4pt] at (p0.north) {copy of $x\in V(G)\setminus N_G[v]$};
\end{tikzpicture}

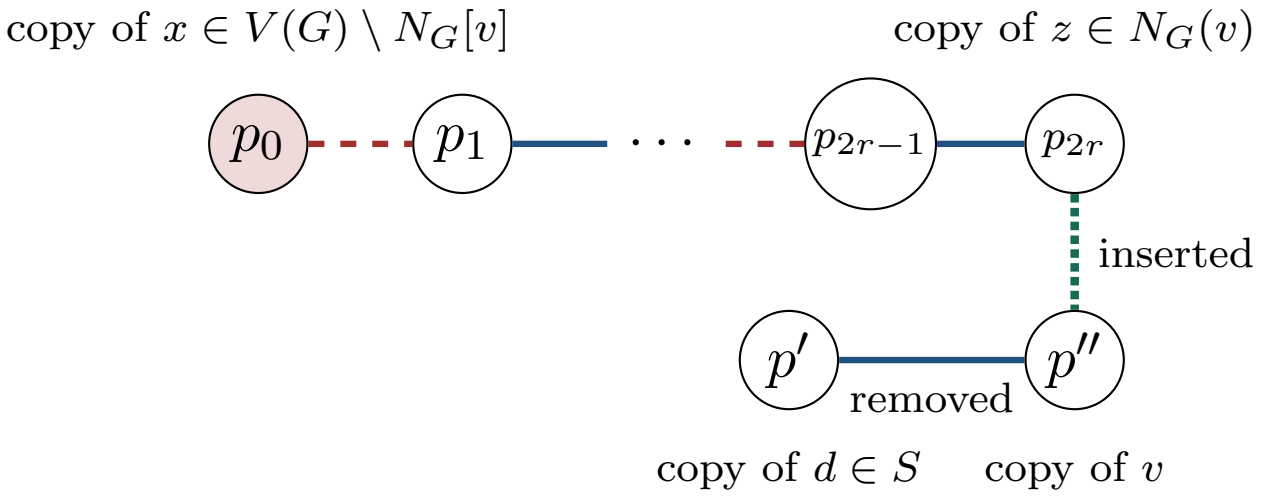
\captionof{figure}{Case 2 in the proof of Lemma~\ref{lem:prefix-replace}.
After switching along the prefix, $p_{2r}$ is uncovered; the $v$-edge
$p'p''$ is then replaced by $p_{2r}p''$. In total $x$ is gained and $d$ is
lost.}
\label{fig:case2}
\end{figurehere}
an exchange since $x\in V(G)\setminus N_G[v]$ and $d\in N_G(v)$. Its $v$-factors are those of
$F_B$ with one factor $vd$ replaced by $vz$, and $z$ is not in conflict.
We choose $d$ so that $C\prec_v B$:
\begin{itemize}
\item if $c_v(B)>0$, let $d$ be a partner in conflict; as in
Lemma~\ref{lem:direct-replace}, the conflict number drops;
\item if $c_v(B)=0$ and $z\notin S$, use Lemma~\ref{lem:repeat} to choose
a repeated partner $d$; the conflict number stays zero and the number of
partners increases;
\item if $c_v(B)=0$ and $z\in S$, take $d=z$; the partners are unchanged
and $\deg_{V(G)\setminus N_G[v]}(C)=\deg_{V(G)\setminus N_G[v]}(B)+1$, because $x\in V(G)\setminus N_G[v]$ and $z\in N_G(v)$.
\end{itemize}
In each case Lemma~\ref{lem:factorization-bound} gives $C\prec_v B$, an
earlier exchange.
\end{proof}

\subsection{Endpoints of paths}

\begin{lemma}[Balance and parity]\label{lem:path-balance}
In Setting~\ref{not:standing}:
\begin{enumerate}
\item $\Delta$ has no $AA$-path and no $BB$-path;
\item $\deg_v(A)=\deg_v(B)$;
\item on every path of $\Delta$, oriented from its $A$-only endpoint,
every copy of $v$ is at an odd position.
\end{enumerate}
\end{lemma}

\begin{proof}
(1) Suppose $P$ is an $AA$-path of length $\ell$. It begins and ends with
an $A$-edge, so $\ell$ is odd, and reversing the orientation sends position
$i$ to $\ell-i$, of the opposite parity. Both endpoints are $A$-only, so
either can be $p_0$. Thus any interior copy can be placed at an even
position by choosing the orientation.

If $P$ contains a copy of $v$, that copy is interior (an endpoint is a
copy of a surplus vertex, and $v$ is not one). Orient $P$ so that the copy
is at an even position $2r$. Switching along $P_{2r}$ gives $B\pi(p_0)/v$
by Lemma~\ref{lem:prefix}, an earlier exchange.

So $P$ contains no copy of $v$. Suppose some copy on $P$ is a copy of a
vertex adjacent to a vertex $d\in S$. By Lemma~\ref{lem:direct-replace}(1)
it is not an endpoint. Orient $P$ so that it is at an even position $2r$,
take a $v$-edge of $\MB$ with partner $d$ (it is not on $P$), and apply
Lemma~\ref{lem:detour}. This gives $B\pi(p_0)/v$, an earlier exchange.

Hence every copy on $P$ is a copy of a vertex with no neighbor in $S$. The
endpoints of $P$ are copies of vertices in $V(G)\setminus N_G[v]$: a surplus vertex in $N_G(v)$
would lie in $S$ by Lemma~\ref{lem:direct-replace}(2), and then the next
copy on $P$, being adjacent to it, would be a copy of a neighbor of a
vertex of $S$.

If $P$ has no copy of a vertex of $N_G(v)$, then all its copies are copies of
vertices of $V(G)\setminus N_G[v]$. Choose $d\in S$ (possible since $k\ge1$), and let
$p_0p_1$ be the first edge of $P$, with $u=\pi(p_0)$ and $w=\pi(p_1)$. Then
$uw$ and $vd$ are edges of $G$ with four distinct endpoints: $u$ and $w$
lie outside $N_G[v]$, while $v$ and $d$ lie in $N_G[v]$. No edge joins them, since $v$ has no
neighbor in $V(G)\setminus N_G[v]$ and $d\in S$ has no neighbor among the vertices of $P$.
This is a gap in $G$ (Figure~\ref{fig:gap-in-proof}), a contradiction.

\begin{figurehere}
\begin{tikzpicture}[x=1.6cm,y=1.1cm]
\node[vertex] (u) at (0,0) {$u$};
\node[vertex] (w) at (1,0) {$w$};
\node[vertex] (v) at (0,-1.2) {$v$};
\node[vertex] (d) at (1,-1.2) {$d$};
\draw[gedge] (u)--(w) (v)--(d);
\draw[nonedge] (u)--(v) (w)--(d) (u)--(d) (w)--(v);
\node[font=\scriptsize,align=left,anchor=west] at (1.45,0) {first edge of $P$,\\ $u,w\in V(G)\setminus N_G[v]$};
\node[font=\scriptsize,align=left,anchor=west] at (1.45,-1.2) {a $v$-factor of $F_B$,\\ $d\in S$};
\node[font=\scriptsize,gray,anchor=east] at (-0.35,-0.6) {no edges};
\end{tikzpicture}

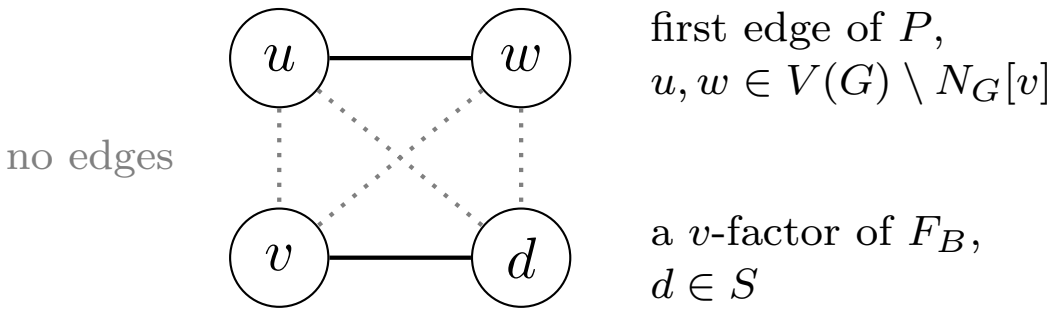
\captionof{figure}{The gap in the proof of Lemma~\ref{lem:path-balance}(1).
Dotted pairs are nonadjacent: $v$ has no neighbor in $V(G)\setminus N_G[v]$, and $d\in S$ has
no neighbor among the vertices of $P$.}
\label{fig:gap-in-proof}
\end{figurehere}
 Therefore $P$ contains a copy of a
vertex of $N_G(v)$, necessarily interior. Orient $P$ so that this copy is at an
even position, and apply Lemma~\ref{lem:prefix-replace} to the prefix
ending there; its hypotheses hold because $\pi(p_0)\in V(G)\setminus N_G[v]$ and $P$ has no
copy of $v$. This is a contradiction, so there is no $AA$-path. Since the
numbers of $AA$-paths and $BB$-paths are equal, there is no $BB$-path
either.

(2) If $\deg_v(A)<k$, the copy $(v,k)$ is $B$-only, so by (1) it is the
end of an $AB$-path. Switching along that path gives $Bx/v$ for the
surplus vertex $x$ at the other end, an earlier exchange.

(3) If a copy of $v$ were at an even position $2r$, switching along
$P_{2r}$ would give $B\pi(p_0)/v$, an earlier exchange.
\end{proof}

Gap-freeness is used only in the proof of Statement (1), to force the path to meet $N_G(v)$, so
that Lemma~\ref{lem:prefix-replace} applies.

By Lemmas~\ref{lem:path-balance} and~\ref{lem:align}, every path of
$\Delta$ is an $AB$-path, no copy of $v$ is an endpoint, and switching
along any single path gives an exchange $Bx/y$ with $x$ a surplus vertex,
$y$ a deficit vertex, and $\deg_v(Bx/y)=k$.

\begin{lemma}[Some surplus vertex lies in $N_G(v)$]\label{lem:surplus-r}
In Setting~\ref{not:standing}, some surplus vertex of $(A,B)$ lies in $N_G(v)$.
\end{lemma}

\begin{proof}
Suppose every surplus vertex lies in $V(G)\setminus N_G[v]$. Orient each path of $\Delta$
from its $A$-only end. If some path has a copy of a vertex of $N_G(v)$ at an
even position, take the first such position $2r$. A copy of $v$ at an odd
position $2i+1<2r$ would be preceded by its neighbor $p_{2i}$, a copy of a
vertex of $N_G(v)$ at an even position, contradicting the choice of $2r$; and
by Lemma~\ref{lem:path-balance}(3) no copy of $v$ is at an even position.
So $P_{2r}$ contains no copy of $v$, and Lemma~\ref{lem:prefix-replace}
gives a contradiction. Hence no even position carries a copy of $v$ or of
a vertex of $N_G(v)$. A copy of $v$ at an odd position would be preceded by a
copy of a vertex of $N_G(v)$ at an even position, so the paths contain no copy
of $v$ at all. Their $B$-only ends lie at even positions, so they are
copies of vertices of $V(G)\setminus N_G[v]$, as are the $A$-only ends.

Switch $\MB$ along all cycles. This gives another factorization of $B$.
Every noncommon $v$-edge lies on a cycle, so the new factorization has
exactly the $v$-factors of $F_A$. Since $\deg_v(A)=k$ by
Lemma~\ref{lem:path-balance}(2), $F_A$ was chosen optimal. Hence
$c_v(B)\le\kappa_v(F_A)=c_v(A)$, and
if equality holds then $s_v(B)\ge|T|=s_v(A)$. Since $A\prec_v B$ and
$\deg_v(A)=\deg_v(B)$, both are equalities. Moreover
$\deg_{V(G)\setminus N_G[v]}(A)=\deg_{V(G)\setminus N_G[v]}(B)$, since each path gains and loses a vertex of $V(G)\setminus N_G[v]$ and
cycles preserve all exponents.

Let $x$ be the first variable in the order of $\mathbf e$ at which the
exponents of $A$ and $B$ differ. Because $A\prec_v B$, the exponent is
larger in $A$, so $x$ is a surplus vertex. Choose an $A$-only copy of $x$;
the path of $\Delta$ starting there ends at a $B$-only copy of a deficit
vertex $y$,
which comes after $x$ in the order of $\mathbf e$. Switching along it
gives $C=Bx/y$ with the same $v$-factors and the same exponent sum over
$V(G)\setminus N_G[v]$ as $B$, and with larger exponent vector. Hence $C\prec_v B$, an
earlier exchange.
\end{proof}

\subsection{Independent partner sets}

By Lemmas~\ref{lem:surplus-r}, \ref{lem:direct-replace}(2)
and~\ref{lem:path-balance}(2), we now have $c_v(B)=0$ and
$\deg_v(A)=\deg_v(B)$. Since $A\prec_v B$, also $c_v(A)=0$. Hence $F_A$
and $F_B$ are optimal with $\kappa_v=0$, so $S$ and $T$ are independent,
$|S|=s_v(B)$ and $|T|=s_v(A)$.

\begin{lemma}[Switching preserves independence]\label{lem:independent-flips}
In Setting~\ref{not:standing}:
\begin{enumerate}
\item switching $\MB$ along any single path of $\Delta$ gives a matching
whose partner set is independent;
\item switching $\MB$ along all cycles of $\Delta$ simultaneously gives a
matching representing $B$ whose partner set is independent.
\end{enumerate}
\end{lemma}

\begin{proof}
(1) Let $P$ be a path, oriented from its $A$-only end $p_0$, and let
$x=\pi(p_0)$. After switching, the partners are those of the $v$-edges
of $\MB$ not on $P$, which lie in $S$, together with those of the
$A$-edges on $P$ at copies of $v$, which lie in $T$. Suppose two partners
are adjacent. As $S$ and $T$ are independent, one of them, $z\in T$, comes
from an $A$-edge on $P$, and the other, $y\in S$, from a $v$-edge
$p'p''$ of $\MB$ not on $P$, with $\pi(p')=y$. Then $y\notin T$.
The $A$-edge with partner $z$ meets a copy of $v$ at an odd position
$2i+1$ (Lemma~\ref{lem:path-balance}(3)); since $p_{2i}p_{2i+1}$ is the
$A$-edge at that copy, the copy of $z$ is $p_{2i}$. If $i=0$, then
$z=\pi(p_0)$ is a surplus vertex adjacent to $y\in S$, which is impossible
by Lemma~\ref{lem:direct-replace}(1). So $i\ge1$. The edge $p'p''$ is
not on $P_{2i}$, and $p_{2i}$ is adjacent to $p'$ because $zy\in E(G)$.
Lemma~\ref{lem:detour} gives the exchange $Bx/v$, an earlier exchange.

(2) Suppose that after switching along all cycles there are adjacent
partners $z$ and $y$. As before, $z\in T$ comes from an $A$-edge on a
cycle, and $y\in S$ comes from a $v$-edge of $\MB$ that was not changed;
then $y\notin T$. This $v$-edge is not common, since a common $v$-edge
has a partner in $T$, and it is not on a cycle, so it lies on a path $P$.
On $P$, oriented from its $A$-only end, the copy of $v$ is at an odd
position $2i+1$ and the edge to the copy of $y$ is the $B$-edge
$p_{2i+1}p_{2i+2}$, so the copy of $y$ is $p_{2i+2}$. Switching along the
cycles does not touch $P$. In the new matching, which still represents
$B$ and in which $P$ is still a path of the difference graph with $\MA$,
apply Lemma~\ref{lem:detour} to the prefix $P_{2i+2}$ and the edge from
the copy of $z$ to its copy of $v$, which lies on a cycle and hence off
$P$. This gives $Bx/v$ with $x=\pi(p_0)$, an earlier exchange.
\end{proof}

\Needspace{6\baselineskip}
\begin{example}[Switching along a cycle]
\label{ex:cycle}
Take the complete graph on $\{u,v,b,d,w,y,z\}$, remove the two edges
$dy$ and $bz$, and attach a leaf $x$ to $u$. This graph is gap-free.
Among the original seven vertices, four vertices would need four
missing edges to induce a gap. Any pair of disjoint edges involving
$xu$ has a joining edge at $u$.

Write $v_1=(v,1)$ and $v_2=(v,2)$, and drop the copy index for the other
vertices, which occur once. Compare the following factorizations of two
generators of degree eight:
\[
\begin{array}{c|cccc|c}
   &\multicolumn{4}{c|}{\text{matching edges}}&\text{partners of }v\\
\hline
 \MB & ub & v_1y & zw & v_2d & y,d\\
 \MA & xu & bv_1 & wd & v_2z & b,z
\end{array}
\]
Both partner sets are independent because $dy$ and $bz$ are missing.
The difference graph consists of the path $x,u,b,v_1,y$ and the
cycle $v_2,z,w,d$ (Figure~\ref{fig:cycle}, top).
\begin{figurehere}
\begin{tikzpicture}[x=1.28cm,y=1cm]
\foreach \i/\t/\lab in {0/x/x,1/u/u,2/b/b,3/v/v_1,4/y/y,5.9/c/v_2,7/z/z}
  \node[vertex] (\t) at (\i,0) {$\lab$};
\node[vertex] (d) at (5.9,-.78) {$d$};
\node[vertex] (w) at (7,-.78) {$w$};
\draw[aedge] (x)--(u) (b)--(v) (c)--(z) (w)--(d);
\draw[bedge] (u)--(b) (v)--(y) (z)--(w) (d)--(c);
\foreach \i/\t/\lab in {0/xp/x,1/up/u,2/bp/b,3/vp/v_1,4/yp/y,5/zp/z,6/cp/v_2}
  \node[vertex] (\t) at (\i,-1.7) {$\lab$};
\draw[aedge] (xp)--(up) (bp)--(vp);
\draw[bedge] (up)--(bp) (vp)--(yp) (zp)--(cp);
\draw[joinedge] (yp)--node[above=3pt,text=black,font=\scriptsize] {inserted} (zp);
\node[font=\scriptsize,below=3pt] at (xp.south) {gained};
\node[font=\scriptsize,below=3pt] at (cp.south) {lost};
\node[font=\small,anchor=east] at (-0.45,0) {$\Delta$:};
\node[font=\small,anchor=east] at (-0.45,-1.7) {detour:};
\end{tikzpicture}

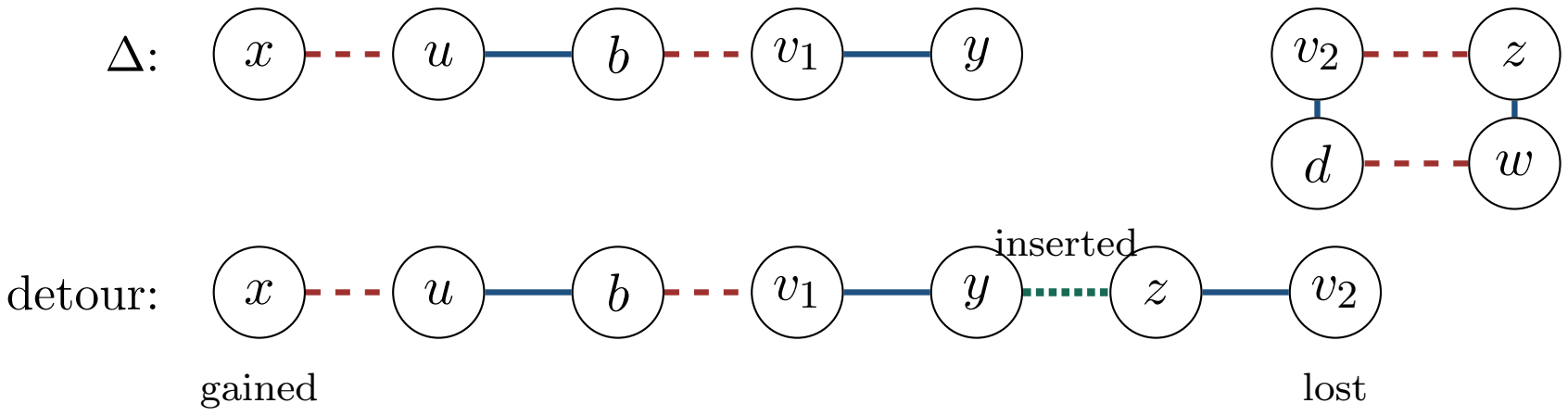
\captionof{figure}{Example~\ref{ex:cycle}. Top: the difference graph, a
path and a cycle. Bottom: after switching along the cycle, the edge
$zv_2$ belongs to the matching; the detour along the prefix
$x,u,b,v_1,y$ uses the dotted edge $yz$ and removes $zv_2$.}
\label{fig:cycle}
\end{figurehere}
After switching along the cycle, the matching still represents $B$, but
its partners are $y$ and $z$, which are adjacent. The detour along the
prefix $x,u,b,v_1,y$ through the inserted edge $yz$ and the edge $zv_2$
gives
\[
C=(xu)(bv)(yz)(wd)=Bx/v,
\]
an exchange gaining the surplus vertex $x$ with $\deg_v(C)=\deg_v(B)-1$.
\end{example}

The change in the number of distinct partners need not be additive.
For instance, start with the $v$-factors $vw,vw,vx$ and replace the two
factors $vw$ by $vy$, one at a time. Either replacement alone gives the
three partners $w,x,y$. Performing both gives the factors $vy,vy,vx$, with
the two partners $x,y$.

\begin{lemma}[Counting partners]\label{lem:support-count}
In Setting~\ref{not:standing}, for each path $P$ of $\Delta$, let $\delta_P$ be the change in the number
of distinct partners when $\MB$ is switched along $P$ alone, and let
$\delta_{\mathrm{cyc}}$ be the change when $\MB$ is switched along all
cycles together. Then
\[
\sum_P\delta_P+\delta_{\mathrm{cyc}}\ \ge\ |T|-|S|.
\]
\end{lemma}

\begin{proof}
Each of these moves changes $\MB$ only on its own components, and all of
them together turn $\MB$ into $\MA$. Compute the left side vertex by
vertex: a move contributes $+1$ for $d$ if it makes $d$ a partner, $-1$
if it removes every occurrence of $d$ as a partner, and $0$ otherwise.
\begin{itemize}
\item If $d\in T\setminus S$, at least one move makes $d$ a partner, and
no move removes it. The total for $d$ is at least $1$.
\item If $d\in S\setminus T$, no move makes $d$ a partner. There are no
common $v$-edges with partner $d$, so a move removes every occurrence of
$d$ only if all $v$-edges of $\MB$ with partner $d$ lie in its components;
hence at most one move does so. The total is at least $-1$.
\item If $d\in S\cap T$, a common $v$-edge with partner $d$ exists by
Lemma~\ref{lem:align}(1), and no move touches it. The total is $0$.
\item Vertices outside $S\cup T$ contribute $0$.
\end{itemize}
Summing gives at least $|T\setminus S|-|S\setminus T|=|T|-|S|$.
\end{proof}

\subsection{Proof of the exchange lemma}

Hà \cite[Lemma~2.5 and Theorem~2.4]{Ha} uses augmenting paths to prove
lexicographic exchanges for configuration ideals associated with charts of
the Rees algebra. Here the comparison concerns
generators of an ordinary power.

\begin{proof}[Proof of Lemma~\ref{lem:layer}]
Assume Setting~\ref{not:standing}; we derive a contradiction. As shown
above, every path of $\Delta$ is an $AB$-path, switching along a path
preserves the exponent of $v$, $c_v(A)=c_v(B)=0$, and $S$ and $T$ are
independent.

\emph{Partners.} Let $P$ be a path and $C$ the generator obtained by
switching along $P$. By Lemma~\ref{lem:independent-flips}(1), the induced
factorization of $C$ has conflict number zero. If $\delta_P>0$, it has more
than $|S|=s_v(B)$ partners, so $C\prec_v B$ by
Lemma~\ref{lem:factorization-bound}, an earlier exchange. Hence
$\delta_P\le0$. By Lemma~\ref{lem:independent-flips}(2), switching along
all cycles gives a factorization of $B$ with conflict number zero, so it
has at most $s_v(B)$ partners, and $\delta_{\mathrm{cyc}}\le0$. Since
$A\prec_v B$ and $c_v(A)=c_v(B)$, we have $s_v(A)\ge s_v(B)$, that is,
$|T|\ge|S|$. Lemma~\ref{lem:support-count} gives
\[
0\le |T|-|S|\le \sum_P\delta_P+\delta_{\mathrm{cyc}}\le 0,
\]
so every $\delta_P$ is zero and $|T|=|S|$. Consequently, for each path $P$
the generator $C$ obtained by switching along $P$ satisfies
$\deg_v(C)=k$, $c_v(C)=0$ and $s_v(C)\ge|S|$; if $s_v(C)>|S|$ then
$C\prec_v B$. So $s_v(C)=s_v(B)$.

\emph{Exponent sum over $V(G)\setminus N_G[v]$.} Cycles preserve all
exponents, so the changes over the paths of the exponent sum over
$V(G)\setminus N_G[v]$ add up to
\[
\deg_{V(G)\setminus N_G[v]}(A)-\deg_{V(G)\setminus N_G[v]}(B).
\]
A
positive change on a path would give an earlier exchange, by the fourth
entry of \eqref{eq:vertex-order}. Since $A\prec_v B$ and the first three
entries of $\tau_v(A)$ and $\tau_v(B)$ agree, $\deg_{V(G)\setminus N_G[v]}(A)\ge\deg_{V(G)\setminus N_G[v]}(B)$.
Hence every change is zero.

\emph{Exponent vector.} Let $x$ be the first variable in the order of
$\mathbf e$ at which $A$ and $B$ differ. Since the first four entries of
the tuples agree and $A\prec_v B$, the exponent of $x$ is larger in $A$.
Choose an $A$-only copy of $x$; the path of $\Delta$ starting there ends
at a $B$-only copy of a deficit vertex $y$, which comes after $x$ in the
order of $\mathbf e$. Switching along it gives $C=Bx/y$, whose tuple agrees with that of $B$ in
the first four entries and has a larger exponent vector. Hence
$C\prec_v B$, an earlier exchange. This contradiction proves the lemma.
\end{proof}

\section{Proofs of the main results}\label{sec:global}

Fix an order $v_1,\dots,v_n$ of the vertices. For
$0\le j\le n$, let $\mathcal B_j$ be the set of generators of $I(G)^q$ whose
exponent at $v_i$ is below the threshold for $1\le i\le j$:
\[
\mathcal B_j=\{B\in\G(I(G)^q):\ \deg_{v_i}(B)<a_{v_i}\ \text{for } 1\le i\le j\}.
\]
Thus
\[
\G(I(G)^q)=\mathcal B_0\supseteq\mathcal B_1\supseteq\cdots
\supseteq\mathcal B_n=\{\text{bounded generators}\},
\]
and $\mathcal B_{j-1}\setminus\mathcal B_j$ consists of the generators for
which $v_j$ is the first vertex, in the chosen order, whose exponent
reaches its threshold. We call $\mathcal B_{j-1}\setminus\mathcal B_j$ the
\emph{$j$th layer}, or the \emph{layer of $v_j$}. The layers and $\mathcal B_n$ partition $\G(I(G)^q)$:
\begin{equation}\label{eq:generator-partition}
\G(I(G)^q)=\mathcal B_n\ \sqcup\
\bigsqcup_{j=1}^{n}(\mathcal B_{j-1}\setminus\mathcal B_j).
\end{equation}

The final order lists $\mathcal B_n$ first and then the layers for
$j=n,n-1,\dots,1$, as in Figure~\ref{fig:layers}.

\begin{figurehere}
\begin{tikzpicture}[x=1cm,y=1cm,>={Stealth[length=2mm]}]
\draw[fill=gray!12] (0,0) rectangle (3,0.9);
\node[align=center,font=\small] at (1.5,0.45) {$\mathcal B_n$};
\draw (3,0) rectangle (5.4,0.9); \node[font=\small] at (4.2,0.3) {layer $n$};
\draw (5.4,0) rectangle (7.8,0.9); \node[font=\small] at (6.8,0.3) {layer $n-1$};
\node at (8.5,0.45) {$\cdots$};
\draw (9.2,0) rectangle (11.6,0.9); \node[font=\small] at (10.2,0.3) {layer $1$};
\node[font=\scriptsize,align=center] at (1.5,-0.45) {bounded generators\\(Lemma~\ref{lem:max-bounded})};
\node[font=\scriptsize] at (4.2,-0.35) {by $\prec_{v_n}$};
\node[font=\scriptsize] at (6.6,-0.35) {by $\prec_{v_{n-1}}$};
\node[font=\scriptsize] at (10.4,-0.35) {by $\prec_{v_1}$};
\draw[->] (0,2.0)--node[above,font=\scriptsize] {position in the order} (11.6,2.0);
\fill (10.9,0.6) circle (1.6pt) node[right,font=\scriptsize] {$B$};
\fill (6.1,0.6) circle (1.6pt) node[left,font=\scriptsize] {$C$};
\draw[->,matchinggreen,thick] (10.85,0.65) to[out=150,in=30] node[above,font=\scriptsize,text=black] {witness $C$ for $(A,B)$ lies earlier} (6.15,0.65);
\end{tikzpicture}

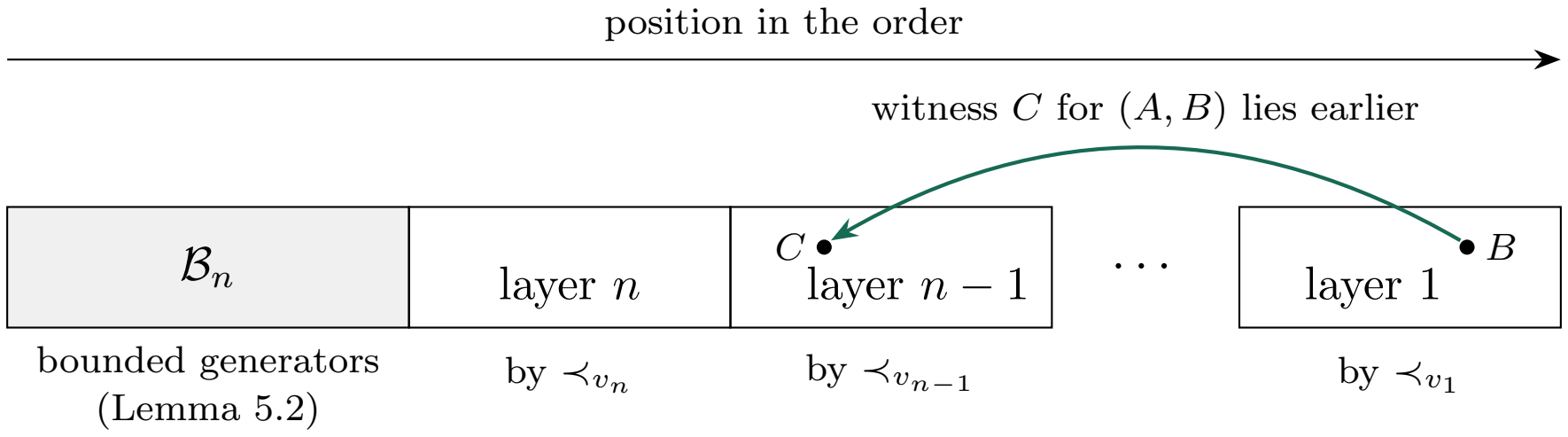
\captionof{figure}{The order of Section~\ref{sec:global}. A generator in
layer $j$ has exponent at least $a_{v_j}$ at $v_j$ and exponent below the
threshold at $v_1,\dots,v_{j-1}$. Its witnesses lie in the same layer or
further left (Lemma~\ref{lem:append}).}
\label{fig:layers}
\end{figurehere}

Landsittel \cite[Proposition~1.3]{Landsittel} concatenates orders of
mixed products for a graph formed by adjoining a star over a vertex cover.
Erey, Hà, Hibi, Kara, and Morey \cite[Ordering~1.5 and Theorem~1.11]{EHHKM}
order powers after a gap-free edge addition by grouping generators
according to the minimum multiplicity of the new edge in a
factorization.

\begin{lemma}[Layers can be appended]\label{lem:append}
Let $1\le j\le n$, and suppose $\mathcal B_j$ is listed in a
linear-quotient order. Append the $j$th layer, listed increasingly with
respect to $\prec_{v_j}$. The resulting list of $\mathcal B_{j-1}$ is a
linear-quotient order.
\end{lemma}

\begin{proof}
Let $A$ come before $B$ in the new list. If $B\in\mathcal B_j$, then
$A\in\mathcal B_j$ and the given order supplies a witness. Suppose $B$ is
in the $j$th layer, so $\deg_{v_j}(B)\ge a_{v_j}$. If $A\in\mathcal B_j$,
then $\deg_{v_j}(A)<a_{v_j}\le\deg_{v_j}(B)$, so $A\prec_{v_j}B$; if $A$
is in the layer, then $A\prec_{v_j}B$ by the order of the layer.
Lemma~\ref{lem:layer} at $v_j$ gives an exchange $C=Bx/y$ gaining a
surplus vertex $x$ of $(A,B)$, with $C\prec_{v_j}B$. By \eqref{eq:lcm},
for $i<j$,
\[
\deg_{v_i}(C)\le\max\{\deg_{v_i}(A),\deg_{v_i}(B)\}<a_{v_i},
\]
so $C\in\mathcal B_{j-1}$. If $C\in\mathcal B_j$, it occurs before the
layer; otherwise $C$ lies in the layer and precedes $B$ there. In both
cases $C$ is a witness for $(A,B)$ by Lemma~\ref{lem:exchange-witness}.
\end{proof}

\begin{lemma}[The highest nonzero bounded power]\label{lem:max-bounded}
If $q>\nu(G^\circ)$, there are no bounded generators of $I(G)^q$.
If $q=\nu(G^\circ)>0$, the bounded generators listed in decreasing
lexicographic order, with respect to any fixed order of the variables, form
a linear-quotient order.
\end{lemma}

\begin{proof}
By Lemma~\ref{lem:represent}, a bounded generator is represented by a
standard matching that uses only copies $(u,i)$ with $i\le a_u-1$, that is,
by a matching of size $q$ in $G^\circ$; conversely a matching of size $q$
in $G^\circ$ represents a bounded generator. Equivalently, $M_0\in I(G)^q$
exactly when $q\le\nu(G^\circ)$, the membership criterion of
\cite[Lemmas~1.2 and~1.5]{LT} for the exponent vector of $M_0$. The first
statement then follows.

Suppose $q=\nu(G^\circ)>0$. Then every matching of size $q$ in $G^\circ$ is
maximum. Let $A$ be earlier and $B$ later in decreasing lexicographic
order, and represent them by standard matchings, which lie in
$G^\circ$. The first variable $x$ at which their exponents differ is a
surplus vertex. Start at an $A$-only copy of $x$ and follow its path in
the difference graph. It is not an $AA$-path: switching along it would
add an edge to the maximum matching $\MB$ inside $G^\circ$. So it ends at a
$B$-only copy of a deficit vertex $y$, which comes after $x$ in the
variable order. Switching along the path stays inside $G^\circ$ and gives
the earlier bounded generator $C=Bx/y$, a witness for $(A,B)$.
\end{proof}

\begin{remark}
The second statement of Lemma~\ref{lem:max-bounded} also follows from a
stronger result of Hibi and Seyed Fakhari \cite[Theorem~4.3]{HSF}: the
highest nonzero bounded power is polymatroidal. Here the exponent bound is
$a_v-1$ at $v$, and the matching correspondence in the proof above
identifies the highest nonzero power with $\nu(G^\circ)$. See also
\cite{HSFExchange} for the strong exchange property of the highest bounded
power.
\end{remark}

We now restate and prove the main results.

\begin{theorem}\label{thm:reduction-main}
Let $G$ be a gap-free graph with no isolated vertices, and
let $q\ge1$. Then $I(G)^q$ has linear quotients if and only if the ideal
generated by the bounded generators of $I(G)^q$ has linear quotients.
\end{theorem}

\begin{proof}
If $I(G)^q$ has linear quotients, Lemma~\ref{lem:restrict} with $M=M_0$ shows
that the ideal generated by the bounded generators has linear quotients. Conversely, start with a
linear-quotient order of $\mathcal B_n$ and apply Lemma~\ref{lem:append}
for $j=n,n-1,\dots,1$. By \eqref{eq:generator-partition}, the final list
contains every generator of $I(G)^q$ exactly once, and it is a
linear-quotient order.
\end{proof}

\begin{theorem}\label{thm:bound-main}
Let $G$ be a gap-free graph with no isolated vertices. Then
$I(G)^q$ has linear quotients for every $q\ge q_0=\max\{1,\nu(G^\circ)\}$.
\end{theorem}

\begin{proof}
Let $q\ge\max\{1,\nu(G^\circ)\}$. By Lemma~\ref{lem:max-bounded}, the set of
bounded generators is empty, or listing it in decreasing lexicographic
order gives a linear-quotient order. Apply Theorem~\ref{thm:reduction-main}.
\end{proof}

\begin{corollary}\label{cor:gapfree}
For a graph with at least one edge, the following are equivalent:
the graph is gap-free; some positive power of its edge ideal
has linear quotients; all sufficiently high powers have
linear quotients.
\end{corollary}

\begin{proof}
By Theorem~\ref{thm:bound}, applied to the graph without its isolated
vertices, gap-freeness implies linear quotients
in all sufficiently high powers, which implies linear quotients
in some power. Conversely, suppose $G$ has two edges $wx$ and $yz$ forming
a gap. The generators of $I(G)^q$ that divide $(wxyz)^{2q}$ are exactly
those of $(wx,yz)^q$, because $wx$ and $yz$ are the only edges among
$w,x,y,z$. By Lemma~\ref{lem:restrict}, a linear-quotient order of
$I(G)^q$ would restrict to one of $(wx,yz)^q$, which is impossible by
Example~\ref{ex:gap}. The obstruction to a linear resolution is due to
Francisco, Hà, and Van Tuyl \cite[Proposition~1.8]{NP}. See also
\cite[proof of Theorem~1.2]{Ha}.
\end{proof}

Bigdeli, Herzog, and Zaare-Nahandi \cite[Theorem~2.1]{BHZ} establish the
characterization by linear presentations and obtain them for every
positive power of a gap-free edge ideal. Since linear quotients implies linear presentations, we recover their result.

\section{Examples and consequences}\label{sec:examples}

\begin{example}[The square of the edge ideal of $C_5$]
\label{ex:pentagon}
Let $G$ have edges $uw$, $wx$, $xy$, $yz$, and $zu$.
It is gap-free because deleting any one vertex leaves a path on four
vertices. Every neighborhood consists of two nonadjacent vertices, so
every threshold is $2$. Therefore $M_0=uwxyz$, $G^\circ=G$, and
$\nu(G^\circ)=2$. In Figure~\ref{fig:pentagon}, $uw$ and $yz$ form a
maximum matching, and the dotted edge $zu$ is their only joining edge.
\begin{figurehere}
\begin{tikzpicture}
\foreach \angle/\t in {150/u,222/w,294/x,6/y,78/z}
  \node[vertex] (\t) at (\angle:1.05cm) {$\t$};
\draw[bedge] (u)--(w) (y)--(z);
\draw[thick] (w)--(x)--(y);
\draw[joinedge] (z)--(u);
\end{tikzpicture}

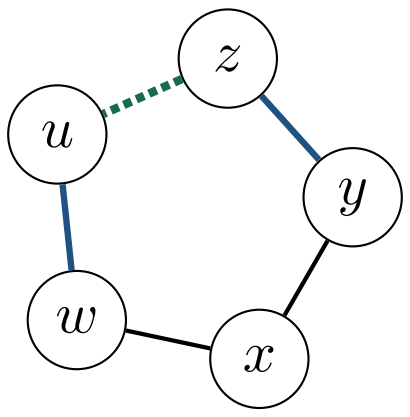
\captionof{figure}{The five-cycle of Example~\ref{ex:pentagon}, with a
maximum matching (thick) and its only joining edge (dotted).}
\label{fig:pentagon}
\end{figurehere}

For the square, the bounded generators are the five squarefree
products. Each omits one vertex, and the remaining four vertices
can be covered by two disjoint edges. Use the vertex order $u,w,x,y,z$
(also within $V(G)\setminus N_G[v]$ and $N_G(v)$ in Section~\ref{sec:one-vertex}) and
decreasing lexicographic order on the bounded generators. Each other
generator lies in the layer of its first squared vertex. In these layers
every factor meets the chosen vertex, and its two neighbors are
independent, so every generator $B$ in the layer of $v$ has $c_v(B)=0$,
and a product with two distinct partners precedes one with a repeated
partner.

\begin{center}
\begin{tabular}{lll}
\textbf{Block} & \textbf{Generators in order} & \textbf{Successive colons}\\
\hline
Bounded generators & $uwxy,\ uwxz,\ uwyz,\ uxyz,\ wxyz$ & $0,\ (y),\ (x),\ (w),\ (u)$\\
Layer of $z$ & $uyz^2$ & $(w,x)$\\
Layer of $y$ & $xy^2z,\ y^2z^2$ & $(u,w),\ (u,x)$\\
Layer of $x$ & $wx^2y,\ x^2y^2$ & $(u,z),\ (w,z)$\\
Layer of $w$ & $uw^2x,\ w^2x^2$ & $(y,z),\ (u,y)$\\
Layer of $u$ & $u^2wz,\ u^2w^2,\ u^2z^2$ & $(x,y),\ (x,z),\ (w,y)$
\end{tabular}
\end{center}

For example, compare $A=uwxz$ among the bounded generators with
$B=y^2z^2$. The quotient $A/\gcd(A,B)$ is $uwx$. The earlier
generator $C=xy^2z=Bx/z$ satisfies $C/\gcd(C,B)=x\mid A/\gcd(A,B)$.
Other orders for the five-cycle are given in
\cite[Proposition~4.2 and Remark~4.3]{EFHHKM} and
\cite[Theorem~5.6]{BDMS}.

For this graph the bound $\nu(G^\circ)=2$ of Theorem~\ref{thm:bound} is
sharp. In any order of the five
edges, relabel so that $zu$ is last. Among the first four edges,
consider $uw$ and $yz$. They are disjoint, and the only edge connecting
one of $u,w$ to one of $y,z$ is $zu$. Therefore the later of $uw,yz$
has no witness for this pair, and the first power fails to have linear
quotients.
\end{example}

\begin{example}[Complete bipartite graphs]\label{ex:bipartite}
In a complete bipartite graph $K_{m,n}$, let $U$ and $W$ be the parts,
of sizes $m,n\ge1$. At a vertex of $U$, the neighborhood is the
independent set $W$, so its threshold is $n$; vertices of $W$ have
threshold $m$. The bound of Theorem~\ref{thm:bound} is
\[
\max\{1,\min\{m(n-1),n(m-1)\}\}.
\]
The complement of $K_{m,n}$ is chordal, so already $I(K_{m,n})$ has a
linear resolution \cite{Froberg}; for $m,n\ge3$ the bound above is much
larger than $1$. In fact every positive power has linear
quotients. A generator of the
$q$th power has total exponent $q$ on each part, and any monomial with
these two totals is a product of $q$ edges. Order the generators by
decreasing lexicographic order. For an earlier $A$ and a later $B$, let
$x$ be the first variable where they differ; it is a surplus vertex. The
equal totals in its part give a deficit vertex $y$ in the same part,
later than $x$. The exchange $Bx/y$ preserves both totals and is earlier
than $B$. The all-powers conclusion also follows from Herzog and Hibi
\cite{HHdepth}, since the complement of $K_{m,n}$, a disjoint union of two
complete graphs, is chordal.
\end{example}

\Needspace{8\baselineskip}
\begin{example}[Anticycles]
If $G$ is the complement of the cycle $C_\ell$, with $\ell\ge5$,
then $G$ is gap-free, since its complement $C_\ell$ has no induced
4-cycle. For each $v$, a set independent
in $G[N_G(v)]$ is a clique in $C_\ell$ on those same vertices.
Such a clique has size at most two, and two consecutive vertices
of the cycle belong to $N_G(v)$, so every threshold is $2$ and
$G^\circ=G$. In particular the bound for the complement of $C_7$ is $3$:
the edges $\{1,3\},\{2,5\},\{4,6\}$ form a matching in this complement,
and no matching of size four fits on seven vertices
(Figure~\ref{fig:anticycle}).
\begin{figurehere}
\begin{tikzpicture}
\foreach \i in {1,...,7} \node[vertex] (n\i) at ({90-360/7*(\i-1)}:1.45cm) {$\i$};
\foreach \i in {1,...,7} \foreach \j in {1,...,7} {
  \pgfmathtruncatemacro{\d}{mod(\j-\i+7,7)}
  \ifnum\i<\j \ifnum\d>1 \ifnum\d<6 \draw[gray!55] (n\i)--(n\j); \fi\fi\fi}
\draw[bedge] (n1)--(n3) (n2)--(n5) (n4)--(n6);
\end{tikzpicture}

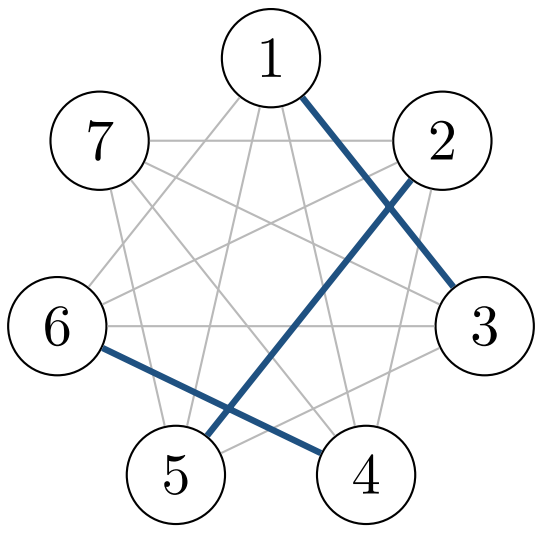
\captionof{figure}{The complement of $C_7$, with a maximum matching drawn
thick. Every vertex is adjacent to all others except its two cyclic
neighbors.}
\label{fig:anticycle}
\end{figurehere}
\end{example}

The bound $q_0=\max\{1,\nu(G^\circ)\}$ of Theorem~\ref{thm:bound} depends
only on the thresholds and the edges of $G$. Counting the vertices of
$G^\circ$ gives a cruder bound that depends only on the thresholds.

\begin{corollary}\label{cor:simple-bound}
Let $G$ be a gap-free graph with no isolated vertices. Then $I(G)^q$ has linear
quotients for every positive $q\ge\lfloor\sum_v(a_v-1)/2\rfloor$.
\end{corollary}

\begin{proof}
A matching of size $\nu(G^\circ)$ uses $2\nu(G^\circ)$ of the
$\sum_v(a_v-1)$ vertices of $G^\circ$. Apply Theorem~\ref{thm:bound}.
\end{proof}

The bound $q_0$ is in general not the smallest power from which $I(G)^q$
has linear quotients. It is sharp for the five-cycle
(Example~\ref{ex:pentagon}), but it can be far from optimal, as shown in Example~\ref{ex:bipartite}. This smallest power is a combinatorial invariant of the graph $G$. We leave this as an open question.

\begin{question}
    What is the smallest value of $q$ such that $I(G)^{q'}$ has linear quotients for every $q'\geq q$? 
\end{question}

\end{document}